\documentclass[11pt,reqno]{amsart}
\usepackage[utf8]{inputenc}
\usepackage{amsmath,amssymb,amsthm,mathrsfs}
\usepackage[margin=2.7cm]{geometry}
\usepackage{enumitem}
\usepackage{xcolor}
\IfFileExists{microtype.sty}{\usepackage{microtype}}{}
\usepackage[colorlinks=true,linkcolor=blue!55!black,citecolor=blue!55!black,urlcolor=blue!55!black,hypertexnames=false]{hyperref}
\numberwithin{equation}{section}
\allowdisplaybreaks[2]
\setlist{itemsep=2pt,topsep=4pt}
\hypersetup{pdftitle={Large solutions for a mixed local-nonlocal elliptic equation in divergence form with variable absorption},
  pdfauthor={Abraham Macancela-Bojorque, Bryan Pichucho}}

\newtheorem{theorem}{Theorem}[section]
\newtheorem{proposition}[theorem]{Proposition}
\newtheorem{lemma}[theorem]{Lemma}
\newtheorem{corollary}[theorem]{Corollary}
\theoremstyle{definition}
\newtheorem{definition}[theorem]{Definition}
\newtheorem{remark}[theorem]{Remark}

\newcommand{\Om}{\Omega}
\newcommand{\pOm}{\partial\Omega}
\newcommand{\RN}{\mathbb{R}^N}
\newcommand{\dd}{\delta}
\newcommand{\ph}{\varphi}
\newcommand{\Lc}{\mathcal{L}}
\newcommand{\eps}{\varepsilon}
\newcommand{\norm}[1]{\lVert #1\rVert}
\newcommand{\dist}{\operatorname{dist}}
\newcommand{\Hm}{\mathcal{H}^{N-1}}
\newcommand{\Lone}{L^1_s(\RN)}
\newcommand{\Acl}{\mathscr{A}}
\newcommand{\thmin}{\vartheta_-}
\newcommand{\thmax}{\vartheta_+}
\newcommand{\dt}{\tilde\delta}
\newcommand{\PV}{\mathrm{P.V.}}
\newcommand{\Ip}{\mathcal{I}}
\newcommand{\hypblock}[1]{\medskip\noindent\textbf{#1.}\ }

\begin{document}

\title[Large solutions for a mixed local--nonlocal equation]{Large solutions for a mixed local--nonlocal\\ elliptic equation in divergence form\\ with variable absorption}

\author{Abraham Macancela-Bojorque}
\address{Departamento de Matem\'atica, Universidad T\'ecnica Federico Santa Mar\'ia, Valpara\'iso, Chile}
\email{amacancela@usm.cl}

\author{Bryan Pichucho}
\address{Departamento de Matem\'atica, Universidad T\'ecnica Federico Santa Mar\'ia, Valpara\'iso, Chile}
\email{bpichucho@usm.cl}

\date{December 28, 2026}

\begin{abstract}
We study large solutions of
$-\operatorname{div}(A(x)\nabla u)+a_s(x)(-\Delta)^s u+w(x)\,\beta(u)=f$ in a bounded smooth
domain $\Om\subset\RN$, with $u=g$ in $\RN\setminus\Om$ and $u\to+\infty$ at $\pOm$. Here $A$
is uniformly elliptic, $(-\Delta)^s$ is the fractional Laplacian with $s\in(0,1)$, the weight $a_s\ge0$ is not identically zero, $w$ is positive, and $\beta$ satisfies the Keller--Osserman condition. The nonlocal
term is of lower order near $\pOm$, so the explosion is governed by the Keller--Osserman profile
$\ph$ of the local part. On the other hand, the nonlocal term only makes sense for functions that
are integrable near $\pOm$. We prove that the integrability of $\ph$ at the origin is necessary
for the existence of large solutions, and that it is also sufficient under mild conditions on
$\ph$, which hold whenever $\beta$ is regularly varying at infinity. For $\beta(t)=t^{q}$ this
means that large solutions exist if and only if $q>3$, whereas the local problem has large
solutions for every $q>1$. At the critical exponent $q=3$ the answer depends on the logarithmic
corrections of $\beta$. We also prove that every
large solution satisfies a lower estimate in terms of the quotient $w/(A\nu\cdot\nu)$ on $\pOm$,
and that large solutions with Keller--Osserman upper growth satisfy the corresponding upper
estimate. When this quotient is constant
on $\pOm$, or when $\ph$ varies slowly at the origin as for $\beta(t)=e^{t}-1$, we obtain the
exact first-order behaviour and uniqueness.
\end{abstract}


\maketitle

\section{Introduction}\label{sec:intro}

It is well known that the equation $\Delta u=\beta(u)$ in a bounded domain has solutions that
blow up on the whole boundary if and only if $\beta$ satisfies the Keller--Osserman condition
\cite{Keller,Osserman}. Such solutions are called \emph{large solutions}. They go back to
Bieberbach \cite{Bieberbach}, who studied $\Delta u=e^{u}$ in a planar domain, and they appear in
stochastic control problems with state constraints \cite{LasryLions}. Their boundary behaviour and
their uniqueness have been studied intensively, see for instance
\cite{BandleMarcus1,BandleMarcus2,CirsteaRadulescu,DiazLetelier,GarciaMelian,LopezGomez,MarcusVeron},
the monograph \cite{DuBook}, the survey \cite{Radulescu} and the references therein. For fully
nonlinear operators we refer to \cite{AlarconQuaas}. For the fractional Laplacian the picture is different, because solutions of
linear problems may already blow up at the boundary and the rate of explosion depends on $s$, see
\cite{Abatangelo,ChenFelmerQuaas,FelmerQuaas}. For large solutions of Keller--Osserman type for
the fractional Laplacian and for more general nonlocal operators we refer to
\cite{Abatangelo2017,ChowdhuryVondracekWagner}, and to \cite{BiocicWagner} for the subordinate
spectral Laplacian.

In recent years, operators obtained by superposing a local and a nonlocal diffusion have
attracted much attention, since they describe processes driven by both a Brownian motion and a
L\'evy flight. We refer to \cite{BDVV2021,BDVV,SVWZ,GarainKinnunen,DeFilippisMingione} for
existence, maximum principles and regularity, and to \cite{Mou,MouZhang} for the viscosity theory
of second order integro-differential equations. As far as we know, large solutions for mixed
local--nonlocal operators have not been considered before. Our purpose here is to establish
existence, nonexistence, boundary behaviour and uniqueness of large solutions for such operators.
Let $\Om\subset\RN$ be a bounded domain with boundary of class $C^{2}$, and let $s\in(0,1)$. We
consider the problem
\begin{align}
  \Lc u:=-\operatorname{div}\bigl(A(x)\nabla u\bigr)+a_s(x)\,(-\Delta)^s u+w(x)\,\beta(u)&=f
  &&\text{in }\Om,\label{eq:main}\\
  u&=g &&\text{in }\RN\setminus\Om,\label{eq:ext}\\
  u(x)&\longrightarrow+\infty &&\text{as }\dd(x):=\dist(x,\pOm)\to0,\label{eq:bc}
\end{align}
where
\begin{equation}\label{eq:fraclap}
  (-\Delta)^s u(x):=c_{N,s}\,\PV\!\int_{\RN}\frac{u(x)-u(y)}{|x-y|^{N+2s}}\,dy
\end{equation}
and $c_{N,s}>0$ is the usual normalization constant. Observe that for $a_s\equiv0$ the operator
$\Lc$ is a semilinear operator in divergence form, and that for $A=I$ and $a_s\equiv1$ its
principal part is the mixed operator $-\Delta+(-\Delta)^s$ studied in \cite{BDVV}. When
$A=a(x)I$, the local part reads $-a\Delta u-\nabla a\cdot\nabla u$, so the equation also covers
drift terms of the form $-\nabla a\cdot\nabla u$. The plus sign in front of $a_s(-\Delta)^s$ is
the one compatible with the comparison principle, since $(-\Delta)^s$ is a nonnegative operator.

Let us describe the new phenomena. Since $2s<2$, the nonlocal term is of lower order near $\pOm$
and the explosion is governed by the Keller--Osserman profile of the local part. The relevant
constant is the quotient $w/(A\nu\cdot\nu)$ on $\pOm$, where $\nu$ is the unit normal.
On the
other hand, $(-\Delta)^s u(x)$ is finite only if $u$ is integrable near $\pOm$. We prove that this
forces the profile to be integrable at the origin, and that this condition is also sufficient
under the mild conditions \eqref{eq:phi1} and \eqref{eq:phi2} below. For $\beta(t)=t^{q}$ the local problem has large
solutions for every $q>1$, while the mixed problem has a large solution if and only if $q>3$. At
the critical exponent the answer depends on the slowly varying part of $\beta$. For instance,
$\beta(t)=t^{3}\log^{a}(e+t)$ with $a\ge0$ gives large solutions if and only if $a>2$.

The threshold $q>3$ depends neither on $s$ nor on $N$. It does not come from the scaling of order
$2s$ of the nonlocal term, but from the integrability of the profile in the direction normal to
$\pOm$. Indeed, by the coarea formula, a function comparable to $\ph(\dd)$ near $\pOm$ is
integrable if and only if $\int_0\ph(t)\,dt<\infty$, which is a one-dimensional condition. The
order $s$ enters only through \eqref{eq:phi1} and \eqref{eq:phi3}, which hold for every
$s\in(0,1)$ when $\beta$ is regularly varying, because the quotients involved are then regularly
varying at the origin with the positive index $2-2s$, see Proposition~\ref{prop:RV}.

Finally, the value of $(-\Delta)^s u$ at a point depends on the values of $u$ near the whole
boundary, so the local Keller--Osserman estimates in small balls are not available. We show that the lower estimate nevertheless holds
for every large solution, while the upper estimate is proved for large solutions whose growth is a
priori bounded by the profile. The two estimates coincide when $w/(A\nu\cdot\nu)$ is constant on
$\pOm$.

\subsection{Hypotheses}\label{subsec:hyp}
Throughout the paper $\alpha\in(0,1)$ is fixed, $\nu(\bar x)$ denotes the inner unit normal to
$\pOm$ at $\bar x$, and $\mathbb{S}^N$ is the space of real symmetric $N\times N$ matrices. We
group the hypotheses in four blocks.

\hypblock{Coefficients and exterior datum}
There are $0<\lambda\le\Lambda$ such that
\begin{gather}\tag{H$_1$}\label{eq:H1}
  A\in C^{1,\alpha}(\overline\Om;\mathbb{S}^{N}),\qquad
  \lambda|\xi|^{2}\le A(x)\xi\cdot\xi\le\Lambda|\xi|^{2}\quad\text{for }x\in\overline\Om,\ \xi\in\RN,
\\\tag{H$_2$}\label{eq:H2}
  a_s\in C^{0,\alpha}(\overline\Om)\qquad\text{and}\qquad a_s\ge0\ \ \text{in }\overline\Om,\quad a_s\not\equiv0,
\\\tag{H$_3$}\label{eq:H3}
  w\in C^{0,\alpha}(\overline\Om)\qquad\text{and}\qquad w>0\ \ \text{in }\overline\Om,
\\\tag{H$_4$}\label{eq:H4}
  g\in C^{0,\alpha}(\RN\setminus\Om)\ \text{is bounded}\qquad\text{and}\qquad g\ge0 .
\end{gather}
Thus $a_s$ may vanish in a part of $\Om$, and even near $\pOm$.
The boundary behaviour is described by the constants
\begin{equation}\label{eq:constants}
\begin{gathered}
  a^{*}:=\max_{\overline\Om}a_s,\qquad w_{*}:=\min_{\overline\Om}w,\\
  \vartheta(\bar x):=\frac{w(\bar x)}{A(\bar x)\nu(\bar x)\cdot\nu(\bar x)}\ \ (\bar x\in\pOm),\qquad
  \thmin:=\min_{\pOm}\vartheta>0,\qquad \thmax:=\max_{\pOm}\vartheta .
\end{gathered}
\end{equation}

\hypblock{Nonlinearity}
For $\beta\colon[0,\infty)\to\mathbb{R}$ we set
\begin{equation}\label{eq:defB}
  B(t):=\int_0^{t}\beta(\tau)\,d\tau,\qquad
  \psi(t):=\int_t^{\infty}\frac{d\tau}{\sqrt{2B(\tau)}} .
\end{equation}
We assume
\begin{gather}\tag{$\beta_1$}\label{eq:beta1}
  \beta\ \text{is locally Lipschitz and nondecreasing on }[0,\infty)\qquad\text{and}\qquad \beta(0)=0,
\\\tag{$\beta_2$}\label{eq:beta2}
  \int^{\infty}\frac{d\tau}{\sqrt{B(\tau)}}<+\infty ,
\\\tag{$\beta_3$}\label{eq:beta3}
  \liminf_{t\to\infty}\frac{\psi(\varrho\,t)}{\psi(t)}>1\qquad\text{for every }\varrho\in(0,1).
\end{gather}
Condition \eqref{eq:beta2} is the Keller--Osserman condition and \eqref{eq:beta3} is the
condition of Bandle and Marcus \cite{BandleMarcus2}. For uniqueness we also use
\begin{equation}\tag{$\beta_4$}\label{eq:beta4}
  t\longmapsto\frac{\beta(t)}{t}\quad\text{is nondecreasing on }(0,\infty).
\end{equation}

\hypblock{Keller--Osserman profile}
Under \eqref{eq:beta1} and \eqref{eq:beta2} the function $\psi$ is a decreasing bijection from an
interval $(t_\beta,\infty)$ onto an interval $(0,\xi_1)$, see Section~\ref{sec:profile}, and its
inverse
\begin{equation}\label{eq:defprofile0}
  \ph:=\psi^{-1}\colon(0,\xi_1)\longrightarrow(t_\beta,\infty)
\end{equation}
is the \emph{Keller--Osserman profile}. It satisfies $\ph''=\beta(\ph)$ and $\ph(\xi)\to+\infty$
as $\xi\to0^{+}$. The nonlocal term requires three conditions on $\ph$. We write
\begin{equation}\label{eq:defIp}
  \Ip(\xi):=\int_0^{\xi}\ph(\tau)\,d\tau\in(0,+\infty],\qquad 0<\xi<\xi_1,
\end{equation}
and we assume
\begin{equation}\tag{$\ph_1$}\label{eq:phi1}
  \Ip(\xi)<\infty\quad\text{for }0<\xi<\xi_1\qquad\text{and}\qquad
  \lim_{\xi\to0^{+}}\frac{\Ip(\xi)}{\xi^{1+2s}\,\beta\bigl(\ph(\xi)\bigr)}=0 ,
\end{equation}
that there are $\xi_0\in(0,\xi_1)$ and $C_0\ge1$ such that
\begin{equation}\tag{$\ph_2$}\label{eq:phi2}
  \beta\bigl(\ph(\xi/2)\bigr)\le C_0\,\beta\bigl(\ph(\xi)\bigr)\qquad\text{for }0<\xi<\xi_0 ,
\end{equation}
and that
\begin{equation}\tag{$\ph_3$}\label{eq:phi3}
  \lim_{\xi\to0^{+}}\frac{\ph(\xi)}{\xi^{2s}\,\beta\bigl(\ph(\xi)\bigr)}=0 .
\end{equation}
Condition \eqref{eq:phi1} contains the integrability of $\ph$ at the origin. The change of
variables $\tau=\psi(r)$ gives
\begin{equation}\label{eq:intprofile}
  \Ip(\xi)=\int_{\ph(\xi)}^{\infty}\frac{r\,dr}{\sqrt{2B(r)}} ,
\end{equation}
so $\ph$ is integrable at the origin if and only if
\begin{equation}\label{eq:KOint}
  \int^{\infty}\frac{r\,dr}{\sqrt{B(r)}}<\infty .
\end{equation}
The second part of \eqref{eq:phi1} says that $\Ip(\xi)$ is negligible with respect to
$\xi^{1+2s}\beta(\ph(\xi))$. Since $\Ip(\xi)\ge\xi\ph(\xi)$, it implies \eqref{eq:phi3}, and
conversely it follows from \eqref{eq:phi3} whenever $\Ip(\xi)\le C\xi\ph(\xi)$ for small $\xi$.
Condition \eqref{eq:phi2} is a doubling property of the absorption along the profile, and
\eqref{eq:phi3} says that the nonlocal term is of lower order with respect to the absorption.
We keep \eqref{eq:phi3} as a separate condition because, unlike \eqref{eq:phi1}, it is used in
the lower estimate, which does not require the integrability of $\ph$. The nonlinearity
$\beta(t)=t^{q}$ satisfies \eqref{eq:beta1}--\eqref{eq:beta4}, \eqref{eq:phi2} and
\eqref{eq:phi3} for every $q>1$ and $s\in(0,1)$, and it satisfies \eqref{eq:phi1} if and only if
$q>3$. The nonlinearity $\beta(t)=e^{t}-1$ satisfies all the conditions, see
Lemma~\ref{lem:models}.

We say that the \emph{standing assumptions} hold if \eqref{eq:H1}--\eqref{eq:H4},
\eqref{eq:beta1}--\eqref{eq:beta3} and \eqref{eq:phi1}--\eqref{eq:phi3} are satisfied.

Let us indicate where each hypothesis is used. The existence result, the upper estimate and the
results on exact behaviour use the standing assumptions. The lower estimate uses none of
\eqref{eq:phi1}, \eqref{eq:phi2} and \eqref{eq:H4}, and the nonexistence result uses neither
\eqref{eq:phi1} nor \eqref{eq:phi2}. Moreover \eqref{eq:phi2} is needed only when $s\ge1/2$, see
Remark~\ref{rem:phi2}.
Condition \eqref{eq:beta4} is used only for uniqueness. For a regularly varying $\beta$ the
conditions on the profile are automatic, except for the integrability of $\ph$. In that case
\eqref{eq:beta2}, \eqref{eq:beta3}, \eqref{eq:phi2} and \eqref{eq:phi3} hold, and
\eqref{eq:phi1} reduces to \eqref{eq:KOint}, see Proposition~\ref{prop:RV}. Thus it suffices to
check \eqref{eq:beta1}, the regular variation of $\beta$ and \eqref{eq:KOint}.

\hypblock{Source}
For $\eta\in[0,1)$ we use the conditions
\begin{equation}\tag{F$^{+}_{\eta}$}\label{eq:Fplus}
  \limsup_{\dd(x)\to0}\frac{f(x)}{w(x)\,\beta\bigl(\ph(\sqrt{(1-\eta)\thmin}\,\dd(x))\bigr)}\le\eta ,
\end{equation}
\begin{equation}\tag{F$^{-}_{\eta}$}\label{eq:Fminus}
  \liminf_{\dd(x)\to0}\frac{f(x)}{w(x)\,\beta\bigl(\ph(\sqrt{(1-\eta)\thmax}\,\dd(x))\bigr)}\ge\eta .
\end{equation}
When $\eta=0$ and $f\ge0$, condition \eqref{eq:Fminus} holds trivially, and \eqref{eq:Fplus}
holds for every bounded $f$. Sources whose explosion at $\pOm$ is of Keller--Osserman type were
studied for the local problem in \cite{DiazG}.

\subsection{Solutions and the admissible class}
We denote by $\Lone$ the space of measurable functions $u$ in $\RN$ such that
\[
  T(u):=\int_{\RN}\frac{|u(y)|}{(1+|y|)^{N+2s}}\,dy<\infty .
\]
If $u\in\Lone$ is of class $C^{2}$ in a neighbourhood of $x$, then $(-\Delta)^s u(x)$ is well
defined and, for every $r>0$,
\begin{equation}\label{eq:split}
  (-\Delta)^s u(x)=c_{N,s}\left[\frac12\int_{B_r}\frac{2u(x)-u(x+z)-u(x-z)}{|z|^{N+2s}}\,dz
  +\int_{\RN\setminus B_r}\frac{u(x)-u(x+z)}{|z|^{N+2s}}\,dz\right],
\end{equation}
where both integrals converge absolutely, see \cite{DNPV}.

\begin{definition}\label{def:solution}
Let $D\subseteq\Om$ be open and let $F\colon D\to\mathbb{R}$. A function $u\in\Lone$ with $u\ge0$
in $D$ is a \emph{classical subsolution} (resp.\ \emph{supersolution}, \emph{solution}) of
$\Lc u=F$ in $D$ if $u\in C^{2}(D)$ and $\Lc u\le F$ (resp.\ $\Lc u\ge F$, $\Lc u=F$) at every
point of $D$. A \emph{large solution} is a classical solution of \eqref{eq:main} in $\Om$ which
satisfies \eqref{eq:ext} a.e.\ in $\RN\setminus\Om$ and \eqref{eq:bc}.
\end{definition}

The sign condition in Definition~\ref{def:solution} is imposed because $\beta$ is only defined on
$[0,\infty)$. Note that a large solution belongs to $\Lone$, hence it is integrable in $\Om$. A large solution
$u$ is called \emph{admissible} if $u=O(\ph(\dd))$ near $\pOm$, that is,
\begin{equation}\label{eq:admissible}
  \limsup_{\dd(x)\to0}\frac{u(x)}{\ph(\dd(x))}<\infty .
\end{equation}
The set of admissible large solutions is denoted by $\Acl$. Condition \eqref{eq:admissible} only
asks for an upper growth of Keller--Osserman type, with an arbitrary
constant. By \ref{P2} below, it holds in particular if $u\le C\ph(\dd/C)+K$ near $\pOm$ for some
$C\ge1$ and $K\ge0$. In the local case it
holds for every large solution, and for \eqref{eq:main} we use it in place of the local estimates
in balls, see Remark~\ref{rem:class}.

\subsection{Main results}
Our first result shows that the integrability of the profile at the origin is the threshold for
the existence of large solutions.

\begin{theorem}[Existence and nonexistence]\label{thm:existence}
Assume \eqref{eq:H1}--\eqref{eq:H4}, \eqref{eq:beta1}--\eqref{eq:beta3} and \eqref{eq:phi3}.
\begin{enumerate}[label=\textup{(\alph*)},leftmargin=2.2em]
\item If \eqref{eq:phi1} and \eqref{eq:phi2} hold and $f\in C^{0,\alpha}_{\mathrm{loc}}(\Om)$ with $f\ge0$ satisfies
  \eqref{eq:Fplus} for some $\eta\in[0,1)$, then \eqref{eq:main}--\eqref{eq:bc} has an admissible
  large solution, that is, $\Acl\neq\emptyset$.
\item If $\int_0^{\xi}\ph(\tau)\,d\tau=+\infty$ for some $\xi\in(0,\xi_1)$, then for every
  $f\in C(\Om)$ with $f\ge0$ problem \eqref{eq:main}--\eqref{eq:bc} has no large solution. More
  precisely, there is no $v\in\Lone\cap C^{2}(\Om)$ with $v\ge0$ a.e.\ in $\RN$, $\Lc v\ge0$ in
  $\Om$ and $v(x)\to+\infty$ as $\dd(x)\to0$.
\end{enumerate}
\end{theorem}

Part (b) is a purely nonlocal effect, since for the Laplacian large solutions exist under the
Keller--Osserman condition alone \cite{Keller,Osserman}. The space $\Lone$ is the natural
one here, since the integrability of $u$ near $\pOm$ is needed to give a meaning to
$(-\Delta)^s u$ at the points where $a_s>0$. In particular the nonexistence holds
even if $a_s$ is supported in a small ball far from $\pOm$.

Under \eqref{eq:phi3}, parts (a) and (b) leave open only the profiles that are integrable at
the origin but do not satisfy \eqref{eq:phi2} or the second condition in \eqref{eq:phi1}. There are no such profiles when $\beta$ is
regularly varying at infinity, that is, when
\begin{equation}\label{eq:RVdef}
  \lim_{t\to\infty}\frac{\beta(\kappa t)}{\beta(t)}=\kappa^{q}\qquad\text{for every }\kappa>0,
\end{equation}
for some $q\in\mathbb{R}$, called the index of $\beta$. In this case $\beta(t)=t^{q}\ell(t)$ with
$\ell$ slowly varying at infinity, see \cite{BGT}, and we obtain a complete characterization.

\begin{corollary}\label{cor:qthree}
Assume \eqref{eq:H1}--\eqref{eq:H4}, let $f\in C^{0,\alpha}(\overline\Om)$ with $f\ge0$, and let
$\beta$ satisfy \eqref{eq:beta1} and \eqref{eq:RVdef} with $q>1$. Then
\eqref{eq:main}--\eqref{eq:bc} has a large solution if and only if \eqref{eq:KOint} holds. Writing
$\beta(t)=t^{q}\ell(t)$, condition \eqref{eq:KOint} holds if $q>3$, fails if $1<q<3$, and for
$q=3$ it holds if and only if
\begin{equation}\label{eq:critical}
  \int^{\infty}\frac{dt}{t\,\sqrt{\ell(t)}}<\infty .
\end{equation}
\end{corollary}

For $\beta(t)=t^{q}$ this gives large solutions if and only if $q>3$. At the critical exponent,
$\beta(t)=t^{3}\log^{a}(e+t)$ with $a\ge0$ satisfies \eqref{eq:beta1} and \eqref{eq:RVdef} with
$q=3$, and \eqref{eq:critical} holds if and only if $a>2$. This dependence on logarithmic
corrections has no analogue in the local problem, where the Keller--Osserman condition holds
for every such $\beta$.

Our second result gives two-sided estimates of the blow-up rate.

\begin{theorem}[Boundary estimates]\label{thm:twosided}
Let $\eta\in[0,1)$ and $f\in C(\Om)$.
\begin{enumerate}[label=\textup{(\roman*)},leftmargin=2.2em]
\item Assume the standing assumptions and \eqref{eq:Fplus}. Let $v$ be a classical subsolution of
  \eqref{eq:main} in $\Om$ with $v\ge0$ a.e.\ in $\RN$ and $v=g$ a.e.\ in $\RN\setminus\Om$, and
  assume that $v$ satisfies \eqref{eq:admissible}. Then
  \begin{equation}\label{eq:upper-concl}
    \limsup_{\dd(x)\to0}\frac{v(x)}{\ph\bigl(\sqrt{(1-\eta)\thmin}\,\dd(x)\bigr)}\le1 .
  \end{equation}
\item Assume \eqref{eq:H1}--\eqref{eq:H3}, \eqref{eq:beta1}--\eqref{eq:beta3}, \eqref{eq:phi3},
  $f\ge0$ and \eqref{eq:Fminus}. Let $v$ be a classical supersolution of
  \eqref{eq:main} in $\Om$ with $v\ge0$ a.e.\ in $\RN$ which satisfies \eqref{eq:bc}. Then
  \begin{equation}\label{eq:lower-concl}
    \liminf_{\dd(x)\to0}\frac{v(x)}{\ph\bigl(\sqrt{(1-\eta)\thmax}\,\dd(x)\bigr)}\ge1 .
  \end{equation}
\end{enumerate}
In particular, under the standing assumptions, if $f\ge0$ satisfies \eqref{eq:Fminus} then every
large solution satisfies \eqref{eq:lower-concl}, and if $f$ satisfies in addition \eqref{eq:Fplus}
then every $u\in\Acl$ satisfies \eqref{eq:upper-concl} and \eqref{eq:lower-concl}.
\end{theorem}

Observe that part (ii) requires neither an a priori bound on $v$ nor the integrability of the
profile. It is the main ingredient in the proof of Theorem~\ref{thm:existence}(b). When
$\vartheta$ is constant on $\pOm$ the two estimates coincide.

\begin{theorem}[Exact behaviour and uniqueness]\label{thm:exact}
Assume the standing assumptions and $\vartheta\equiv\vartheta_0$ on $\pOm$ for a constant
$\vartheta_0>0$. Let $\eta\in[0,1)$ and let $f\in C^{0,\alpha}_{\mathrm{loc}}(\Om)$ with $f\ge0$
satisfy
\begin{equation}\label{eq:exact-hyp}
  \lim_{\dd(x)\to0}\frac{f(x)}{w(x)\,\beta\bigl(\ph(\sqrt{(1-\eta)\vartheta_0}\,\dd(x))\bigr)}=\eta .
\end{equation}
Then $\Acl\neq\emptyset$ and every $u\in\Acl$ satisfies
\begin{equation}\label{eq:exact-concl}
  \lim_{\dd(x)\to0}\frac{u(x)}{\ph\bigl(\sqrt{(1-\eta)\vartheta_0}\,\dd(x)\bigr)}=1 .
\end{equation}
If in addition $\beta$ satisfies \eqref{eq:beta4}, then $\Acl$ has exactly one element.
\end{theorem}

The condition on $\vartheta$ holds, for instance, when $A=I$ and $w$ is constant on $\pOm$. For
a nonconstant $\vartheta$ the first-order behaviour is still determined when the profile varies
slowly at the origin, that is,
\begin{equation}\label{eq:slow}
  \lim_{\xi\to0^{+}}\frac{\ph(\kappa\xi)}{\ph(\xi)}=1\qquad\text{for every }\kappa>0 .
\end{equation}

\begin{theorem}[Slowly varying profiles]\label{thm:slow}
Assume the standing assumptions and \eqref{eq:slow}. Let $f\in C^{0,\alpha}_{\mathrm{loc}}(\Om)$
with $f\ge0$ satisfy
\begin{equation}\label{eq:slow-hyp}
  \lim_{\dd(x)\to0}\frac{f(x)}{\beta\bigl(\ph(\sqrt{\thmin}\,\dd(x))\bigr)}=0 .
\end{equation}
Then $\Acl\neq\emptyset$ and every $u\in\Acl$ satisfies
\begin{equation}\label{eq:slow-concl}
  \lim_{\dd(x)\to0}\frac{u(x)}{\ph(\dd(x))}=1 .
\end{equation}
If in addition $\beta$ satisfies \eqref{eq:beta4}, then $\Acl$ has exactly one element.
\end{theorem}

The explicit rates for $\beta(t)=t^{q}$ and $\beta(t)=e^{t}-1$ are given in
Corollaries~\ref{cor:power} and~\ref{cor:exp}, and the first-order behaviour for regularly varying
nonlinearities in Corollary~\ref{cor:RVrate}. For instance, if $A=I$, $w\equiv\varpi$ and
$\beta(t)=t^{q}$ with $q>3$, the unique admissible large solution satisfies
\[
  \lim_{\dd(x)\to0}u(x)\,\dd(x)^{\frac{2}{q-1}}=\left(\frac{2(q+1)}{\varpi\,(q-1)^{2}}\right)^{\frac{1}{q-1}},
\]
which is the rate of the local problem \cite{BandleMarcus1}. Thus the fractional diffusion does
not modify the first-order rate, but it restricts the range of exponents.

\begin{remark}\label{rem:class}
The upper bound \eqref{eq:admissible} controls the interaction between $u$ and its own values near
$\pOm$. In the local case this interaction does not exist, and the upper estimate follows from
barriers in small balls $B\subset\Om$. For \eqref{eq:main}, the comparison with such a barrier
requires truncating $u$ outside $B$, which produces in $B$ the additional source
\[
  c_{N,s}\,a_s(x)\int_{\RN\setminus B}\frac{u(y)}{|x-y|^{N+2s}}\,dy .
\]
Since $u$ is only known to be integrable near $\pOm$, this term is not controlled pointwise by the
absorption, and large values of $u$ near $\pOm$ make it large. For this reason some a priori
control of the form \eqref{eq:admissible} seems unavoidable in our approach. We do not know whether
every large solution of \eqref{eq:main}--\eqref{eq:bc} belongs to $\Acl$. Observe that \eqref{eq:admissible} is the natural Keller--Osserman upper bound. For
$\beta(t)=e^{t}-1$ it reads $u=O(|\log\dd|)$, which is weaker than the bound
$u\le\ph(\dd/C)+K=2|\log\dd|+O(1)$. The lower bound, on the contrary, holds for every large solution by
Theorem~\ref{thm:twosided}(ii).
\end{remark}

\subsection{Main ideas}
The comparison principle is elementary. It follows from the maximum principle after adding to
the difference of a subsolution and a supersolution a small multiple of a bounded strict
subsolution of the linear operator, see Lemma~\ref{lem:comp}. The other arguments rest on two estimates of $(-\Delta)^s$ for functions
shaped like the profile near $\pOm$, an upper bound for nonnegative functions
(Lemma~\ref{lem:upperfrac}) and a lower bound for the barriers $\ph(c(\dd-\mu))$
(Lemma~\ref{lem:lowerfrac}). Both errors are of order
$\dd^{2-2s}\beta(\ph)+\dd^{-2s}\ph+\dd^{-1-2s}\Ip$, which is negligible with respect to the
absorption by \eqref{eq:phi1}--\eqref{eq:phi3}. For existence
we solve the Dirichlet problem in the inner domains $\{\dd>1/k\}$ with exterior data built from the
barriers, using the theory of Mou and Zhang \cite{MouZhang}, and we let $k\to\infty$. For the upper
estimate we truncate the subsolution outside $\{\dd>\mu\}$, which produces an extra source
controlled by the a priori bound (Lemma~\ref{lem:tail}).

The lower estimate is the most delicate step. As in the local case we compare $v$ with bounded
barriers of the form $\ph(c(\dd+\mu))-\mathrm{const}$. Such a barrier is positive near $\pOm$ and
vanishes outside $\Om$, and this jump makes its fractional Laplacian of order
$\dd^{-2s}\ph(c\mu)$, which is not controlled by the absorption in a layer of width $o(\mu)$ near
$\pOm$. We subtract from the barrier a multiple of $\dd^{1-s}$, localized in this layer. Its local
part is of order $-\dd^{-1-s}$ and absorbs the jump term, while its size is negligible with
respect to $\ph(c\mu)$. This gives the lower estimate for every large supersolution, without a
priori bounds. Since a large solution is integrable near $\pOm$, the lower estimate forces the
integrability of $\ph$, which is Theorem~\ref{thm:existence}(b).

The paper is organized as follows. In Section~\ref{sec:profile} we study the Keller--Osserman
profile. In Section~\ref{sec:nonlocal} we collect properties of the distance function and estimate
the fractional Laplacian of the barriers. In Section~\ref{sec:comparison} we prove the comparison
principle and solve the Dirichlet problem with bounded exterior data. In
Section~\ref{sec:existence} we prove Theorem~\ref{thm:existence}(a). In
Section~\ref{sec:asymptotics} we prove Theorem~\ref{thm:twosided} and
Theorem~\ref{thm:existence}(b). In Section~\ref{sec:uniqueness} we prove Theorems~\ref{thm:exact}
and~\ref{thm:slow}, we study regularly varying nonlinearities and prove
Corollary~\ref{cor:qthree}, and we treat the model nonlinearities.

\section{The Keller--Osserman profile}\label{sec:profile}

The first three results concern only $\beta$ and are essentially contained in \cite{BandleMarcus2}.
We include the proofs for the reader's convenience.

\begin{lemma}\label{lem:KO}
Assume \eqref{eq:beta1} and \eqref{eq:beta2}. Then
\begin{equation}\label{eq:KO}
  \lim_{t\to\infty}\frac{t}{\sqrt{B(t)}}=0,\qquad
  \lim_{t\to\infty}\frac{\beta(t)}{t}=+\infty,\qquad
  \lim_{t\to\infty}\frac{\sqrt{2B(t)}}{\beta(t)}=0 .
\end{equation}
\end{lemma}

\begin{proof}
Since $B$ is nondecreasing, $B(\tau)\le B(2t)$ for $t\le\tau\le2t$, and therefore
\[
  \int_t^{2t}\frac{d\tau}{\sqrt{B(\tau)}}\ge \frac{t}{\sqrt{B(2t)}} .
\]
The left-hand side tends to $0$ by \eqref{eq:beta2}, so $2t/\sqrt{B(2t)}\to0$, which is the first
limit. Since $\beta$ is nondecreasing, $B(t)\le t\,\beta(t)$, hence
$\beta(t)/t\ge B(t)/t^{2}\to\infty$. Using again $B(t)\le t\beta(t)$ we get
$2B(t)/\beta(t)^{2}\le2t/\beta(t)\to0$.
\end{proof}

By Lemma~\ref{lem:KO}, $\beta$ is not identically zero, so $t_\beta:=\max\{t\ge0:\ \beta(t)=0\}$ is
well defined and $\beta>0$ on $(t_\beta,\infty)$. Hence $B>0$ on $(t_\beta,\infty)$, and by
\eqref{eq:beta2} the function $\psi$ is finite, continuous and strictly decreasing on
$(t_\beta,\infty)$, with $\psi(t)\to0$ as $t\to\infty$. Let
\[
  \xi_1:=\lim_{t\to t_\beta^{+}}\psi(t)\in(0,+\infty].
\]
The profile $\ph=\psi^{-1}$ is defined on $(0,\xi_1)$, it is strictly decreasing, and
$\ph(\xi)\to+\infty$ as $\xi\to0^{+}$. Differentiating $\psi(\ph(\xi))=\xi$ we obtain
$\ph\in C^{2}(0,\xi_1)$ with
\begin{equation}\label{eq:profileODE}
  \ph'(\xi)=-\sqrt{2B(\ph(\xi))},\qquad \ph''(\xi)=\beta(\ph(\xi))>0\qquad\text{for }0<\xi<\xi_1 .
\end{equation}
Since $\beta$ is nondecreasing and $\ph$ is decreasing, $\ph''$ is nonincreasing. By
Lemma~\ref{lem:KO},
\begin{equation}\label{eq:ratio0}
  \lim_{\xi\to0^{+}}\frac{|\ph'(\xi)|}{\ph''(\xi)}
  =\lim_{\xi\to0^{+}}\frac{\sqrt{2B(\ph(\xi))}}{\beta(\ph(\xi))}=0 .
\end{equation}

The next lemma is the form in which \eqref{eq:beta3} is used, see \cite[Lemma~C]{BandleMarcus2}.

\begin{lemma}\label{lem:BM}
Assume \eqref{eq:beta1}--\eqref{eq:beta3}. For every $k>1$ there exist
$\theta_k\in(0,1)$ and $\xi_k>0$ such that
\begin{equation}\label{eq:BM}
  \ph\bigl((1-\theta)\xi\bigr)\le k\,\ph(\xi)\qquad
  \text{for all }\theta\in[0,\theta_k]\ \text{and}\ \xi\in(0,\xi_k] .
\end{equation}
\end{lemma}

\begin{proof}
Apply \eqref{eq:beta3} with $\varrho=1/k$. There are $b_k>0$ and $\tau_0>k\,t_\beta$ such that
\[
  \psi(\tau/k)\ge(1+b_k)\,\psi(\tau)\qquad\text{for }\tau\ge\tau_0 .
\]
Put $\theta_k:=b_k/(1+b_k)$ and $\xi_k:=\psi(\tau_0/k)$. If $0<\xi\le\xi_k$, then
$t:=\ph(\xi)\ge\tau_0/k$, and the choice $\tau=kt$ gives
\[
  \psi(kt)\le \frac{\psi(t)}{1+b_k}=(1-\theta_k)\,\xi\le (1-\theta)\,\xi
  \qquad\text{for }\theta\in[0,\theta_k] .
\]
Since $\ph$ is decreasing, we obtain $kt\ge\ph((1-\theta)\xi)$, which is \eqref{eq:BM}.
\end{proof}

\begin{lemma}\label{lem:growth}
Assume \eqref{eq:beta1} and \eqref{eq:beta2}, and assume that there are $q>1$ and $t_*>t_\beta$ such
that $t\mapsto\beta(t)/t^{q}$ is nondecreasing on $[t_*,\infty)$. Then \eqref{eq:beta3} holds.
\end{lemma}

\begin{proof}
For $\tau\ge t_*$ put $m(\tau):=\beta(\tau)/\tau^{q}$, which is positive and nondecreasing. For
$t\ge t_*$,
\[
  B(t)-B(t_*)=\int_{t_*}^{t}\tau^{q}m(\tau)\,d\tau\le m(t)\,\frac{t^{q+1}}{q+1}=\frac{t\,\beta(t)}{q+1} .
\]
Hence $\tau\mapsto(B(\tau)-B(t_*))\tau^{-q-1}$ is nondecreasing on $[t_*,\infty)$, that is,
\[
  B(\tau)-B(t_*)\ge \bigl(B(t)-B(t_*)\bigr)\Bigl(\frac{\tau}{t}\Bigr)^{q+1}\qquad\text{for }\tau\ge t\ge t_* .
\]
Since $B(t)\to\infty$, there is $t_1\ge t_*$ with $B(t)\ge2B(t_*)$ for $t\ge t_1$. For
$\tau\ge t\ge t_1$ we then have $B(\tau)\ge\frac12B(t)(\tau/t)^{q+1}$, and therefore
\begin{equation}\label{eq:psibound}
  \psi(t)\le \frac{1}{\sqrt{B(t)}}\int_t^{\infty}\Bigl(\frac{t}{\tau}\Bigr)^{\frac{q+1}{2}}d\tau
  =\frac{2}{q-1}\,\frac{t}{\sqrt{B(t)}}\qquad\text{for }t\ge t_1 .
\end{equation}
Let $\varrho\in(0,1)$ and $\varrho t\ge t_1$. Since $B$ is nondecreasing,
\[
  \psi(\varrho t)-\psi(t)=\int_{\varrho t}^{t}\frac{d\tau}{\sqrt{2B(\tau)}}\ge \frac{(1-\varrho)\,t}{\sqrt{2B(t)}} .
\]
Dividing by $\psi(t)$ and using \eqref{eq:psibound} we obtain
\[
  \frac{\psi(\varrho t)}{\psi(t)}\ge 1+\frac{(1-\varrho)(q-1)}{2\sqrt2},
\]
which proves \eqref{eq:beta3}.
\end{proof}

We now collect the properties of $\ph$ used in the estimates of the nonlocal term.

\begin{lemma}\label{lem:profile}
Assume \eqref{eq:beta1}--\eqref{eq:beta3} and \eqref{eq:phi3}. There is
$\xi_*>0$ such that \ref{P1}--\ref{P4} below hold. Property \ref{P4} is the only one that
involves \eqref{eq:phi1}, and the second inequality in \ref{P2} is the only one that involves
\eqref{eq:phi2}.
\begin{enumerate}[label=\textup{(P\arabic*)},leftmargin=2.6em]
\item\label{P1} $|\ph'(\xi)|\le\ph''(\xi)$ for $0<\xi<\xi_*$.
\item\label{P2} For every $\kappa\in(0,1]$ there is $C_\kappa\ge1$ such that
  $\ph(\kappa\xi)\le C_\kappa\ph(\xi)$ for $0<\xi<\xi_*$. If \eqref{eq:phi2} holds, then
  also $\ph''(\kappa\xi)\le C_\kappa\ph''(\xi)$ for $0<\xi<\xi_*$.
\item\label{P3} The nondecreasing function
  \[
    \omega(\xi):=\sup_{0<\tau\le\xi}\frac{\ph(\tau)}{\tau^{2s}\ph''(\tau)},\qquad 0<\xi<\xi_*,
  \]
  is finite and $\omega(\xi)\to0$ as $\xi\to0^{+}$. Moreover $\xi^{2s}\ph''(\xi)\to+\infty$ as
  $\xi\to0^{+}$.
\item\label{P4} If \eqref{eq:phi1} holds, the nondecreasing function
  \[
    \omega_1(\xi):=\sup_{0<\tau\le\xi}\frac{\Ip(\tau)}{\tau^{1+2s}\ph''(\tau)},\qquad 0<\xi<\xi_*,
  \]
  is finite and $\omega_1(\xi)\to0$ as $\xi\to0^{+}$.
\end{enumerate}
\end{lemma}

\begin{proof}
By \eqref{eq:ratio0} there is $\hat\xi>0$ with $|\ph'|\le\ph''$ on $(0,\hat\xi)$. Let $\theta_2$ and
$\xi_2$ be given by Lemma~\ref{lem:BM} with $k=2$, and set
$\xi_*:=\min\{\xi_0,\hat\xi,\xi_2,\xi_1/2\}$, where $\xi_0$ is omitted if \eqref{eq:phi2} is
not assumed. Then \ref{P1} holds.

Let $\kappa\in(0,1)$ and let $j\in\mathbb{N}$ with $(1-\theta_2)^{j}\le\kappa$ and
$2^{-j}\le\kappa$. Since $\ph$ is decreasing and $\ph''$ is nonincreasing, applying
\eqref{eq:BM} and, for the second inequality, \eqref{eq:phi2} $j$ times gives
\[
  \ph(\kappa\xi)\le\ph\bigl((1-\theta_2)^{j}\xi\bigr)\le2^{j}\ph(\xi),\qquad
  \ph''(\kappa\xi)\le\ph''(2^{-j}\xi)\le C_0^{j}\ph''(\xi).
\]
This proves \ref{P2}.

The function $\ph/(\tau^{2s}\ph'')$ is continuous on $(0,\xi_*)$ and tends to $0$ at the origin
by \eqref{eq:phi3}, so $\omega$ is finite and $\omega(\xi)\to0$. Moreover
\[
  \xi^{2s}\ph''(\xi)\ge \frac{\ph(\xi)}{\omega(\xi)}\ \longrightarrow\ +\infty ,
\]
which proves \ref{P3}. Under \eqref{eq:phi1}, the function $\Ip/(\tau^{1+2s}\ph'')$ is continuous
and positive on $(0,\xi_*)$ and tends to $0$ at the origin, which gives \ref{P4}.
\end{proof}

\section{The distance function and the nonlocal term}\label{sec:nonlocal}

\subsection{Notation and conventions}
Let $\kappa_\Om$ be the maximum of the absolute values of the principal curvatures of $\pOm$,
and let $L_\nu$ be the Lipschitz constant of $\nu$ on $\pOm$. For $\mu,t>0$ we write
\[
  \Gamma_\mu:=\{x\in\Om:\ 0<\dd(x)<\mu\},\qquad D_\mu:=\{x\in\Om:\ \dd(x)>\mu\},\qquad
  S_t:=\{x\in\Om:\ \dd(x)=t\}.
\]
All the barriers below have the form $\ph(c\,\cdot)$ with $c\le c_{\max}:=\sqrt{2\thmax}+1$. We fix
$\mu_\Om>0$ so small that
\begin{equation}\label{eq:muOm}
  \mu_\Om\kappa_\Om\le\tfrac12,\qquad \mu_\Om L_\nu\le\tfrac12,\qquad c_{\max}\mu_\Om<\xi_*,
\end{equation}
and that the conclusions of Lemma~\ref{lem:distance} below hold. In the sequel $C$ denotes a
positive constant depending only on $N$, $s$, $\Om$, $A$, $a_s$, $w$, $\beta$ and on the parameters
indicated in each statement. Its value may change from line to line.

\begin{lemma}\label{lem:distance}
The following properties hold.
\begin{enumerate}[label=\textup{(\alph*)},leftmargin=2em]
\item $\dd\in C^{2}(\Gamma_{\mu_\Om})$, $|\nabla\dd|=1$ and $|D^{2}\dd|\le2\kappa_\Om$ in
  $\Gamma_{\mu_\Om}$. Every $x\in\Gamma_{\mu_\Om}$ has a unique nearest point $\pi(x)\in\pOm$,
  and $x=\pi(x)+\dd(x)\,\nu(\pi(x))$.
\item $|\pi(x)-\pi(y)|\le4|x-y|$ for $x,y\in\Gamma_{\mu_\Om}$.
\item There is $C_\Om>0$ such that, for every $t\in(0,\mu_\Om)$,
  \[
    \Hm\bigl(S_t\cap B_r(z)\bigr)\le C_\Om\,r^{N-1}\quad\text{for }z\in\RN,\ r>0,
  \]
  and $2^{1-N}\Hm(\pOm)\le\Hm(S_t)\le(3/2)^{N-1}\Hm(\pOm)$.
\item The function $a(x):=A(x)\nabla\dd(x)\cdot\nabla\dd(x)$ satisfies $\lambda\le a\le\Lambda$ in
  $\Gamma_{\mu_\Om}$, and
  \begin{equation}\label{eq:MOm}
    M_\Om:=\sup_{\Gamma_{\mu_\Om}}\bigl|\operatorname{div}\bigl(A\nabla\dd\bigr)\bigr|<\infty .
  \end{equation}
  Moreover, for every $\eps>0$ there is $\mu_\eps\in(0,\mu_\Om)$ such that
  \begin{equation}\label{eq:thetaclose}
    \thmin-\eps\le\frac{w(x)}{a(x)}\le\thmax+\eps\qquad\text{for }x\in\Gamma_{\mu_\eps}.
  \end{equation}
\end{enumerate}
\end{lemma}

\begin{proof}
Part (a) is \cite[Lemma~14.16]{GilbargTrudinger} together with the formula for the eigenvalues
of $D^{2}\dd$ in \cite[Lemma~14.17]{GilbargTrudinger}, which are bounded in absolute value by
$\kappa_\Om/(1-\kappa_\Om\dd)\le2\kappa_\Om$.

For (b), write
\[
  x-y=\pi(x)-\pi(y)+\dd(x)\,\nu(\pi(x))-\dd(y)\,\nu(\pi(y)).
\]
Since $\dd$ is $1$-Lipschitz and $\dd(y)L_\nu\le1/2$,
\[
  |\pi(x)-\pi(y)|\le|x-y|+|\dd(x)-\dd(y)|+\dd(y)L_\nu|\pi(x)-\pi(y)|
  \le2|x-y|+\tfrac12|\pi(x)-\pi(y)| ,
\]
which gives (b).

For (c), the map $\Phi_t(\bar y):=\bar y+t\nu(\bar y)$ is a $C^{1}$ bijection from $\pOm$ onto
$S_t$ with inverse $\pi|_{S_t}$, and its tangential Jacobian $\prod_{i}(1-t\kappa_i)$ lies in
$[2^{1-N},(3/2)^{N-1}]$, see \cite[Section~14.6]{GilbargTrudinger}. The area formula gives
the two bounds on $\Hm(S_t)$. If $S_t\cap B_r(z)$ contains a point $y_0$, then by (b) it is
contained in $\Phi_t(\pOm\cap B_{8r}(\pi(y_0)))$, and the area formula gives
\[
  \Hm\bigl(S_t\cap B_r(z)\bigr)\le (3/2)^{N-1}\,\Hm\bigl(\pOm\cap B_{8r}(\pi(y_0))\bigr).
\]
Since $\pOm$ is a compact hypersurface of class $C^{2}$, the right-hand side is bounded by a
constant times $r^{N-1}$.

For (d), $a\ge\lambda|\nabla\dd|^{2}=\lambda$, and
\[
  \operatorname{div}(A\nabla\dd)=\sum_{i,j}\partial_iA_{ij}\,\partial_j\dd+\operatorname{tr}\bigl(AD^{2}\dd\bigr)
\]
is bounded by \eqref{eq:H1} and (a). Since $\nabla\dd=\nu\circ\pi$ extends continuously to $\pOm$,
the function $w/a$ extends continuously to $\overline{\Gamma_{\mu_\Om/2}}$ with boundary values
$\vartheta$, and \eqref{eq:thetaclose} follows from uniform continuity.
\end{proof}

For a function $\Phi=h(\dd)$ with $h\in C^{2}$, Lemma~\ref{lem:distance} gives, in
$\Gamma_{\mu_\Om}$,
\begin{equation}\label{eq:localprofile}
  -\operatorname{div}\bigl(A\nabla\Phi\bigr)=-a\,h''(\dd)-h'(\dd)\,\operatorname{div}(A\nabla\dd),
  \qquad
  |D^{2}\Phi|\le|h''(\dd)|+2\kappa_\Om|h'(\dd)| .
\end{equation}
We also use a regularized distance. Fix $h_0\in C^{\infty}([0,\infty))$ with $0\le h_0'\le1$,
$h_0(t)=t$ on $[0,\mu_\Om/4]$ and $h_0$ constant on $[\mu_\Om/2,\infty)$, and put
$\dt:=h_0\circ\dd$. Then $\dt\in C^{2}(\Om)$ has bounded first and second derivatives,
$\dt=\dd$ in $\Gamma_{\mu_\Om/4}$, and
\begin{equation}\label{eq:dtbounds}
  \min\{\dd,\mu_\Om/4\}\le\dt\le\min\{\dd,\mu_\Om/2\}\qquad\text{in }\Om .
\end{equation}

\subsection{Integrals near the boundary}
The next estimate is the basic tool to control integrals over layers near $\pOm$.

\begin{lemma}\label{lem:layer}
There is $C>0$, depending only on $N$, $s$ and $\Om$, such that for every $x\in\Om$, every
$r>0$ and every measurable $h\colon(0,\mu_\Om)\to[0,\infty)$,
\begin{equation}\label{eq:layer}
  \int_{\Gamma_{\mu_\Om}\setminus B_r(x)}\frac{h(\dd(y))}{|x-y|^{N+2s}}\,dy
  \le C\int_0^{\mu_\Om}\frac{h(t)}{\max\{r,|\dd(x)-t|\}^{1+2s}}\,dt .
\end{equation}
\end{lemma}

\begin{proof}
Since $|\nabla\dd|=1$ in $\Gamma_{\mu_\Om}$, the coarea formula \cite[Theorem~3.11]{EvansGariepy}
gives
\[
  \int_{\Gamma_{\mu_\Om}\setminus B_r(x)}\frac{h(\dd(y))}{|x-y|^{N+2s}}\,dy
  =\int_0^{\mu_\Om}h(t)\int_{S_t\setminus B_r(x)}\frac{d\Hm(y)}{|x-y|^{N+2s}}\,dt .
\]
Fix $t$ and put $\bar r:=\max\{r,|\dd(x)-t|\}$. Since $\dd$ is $1$-Lipschitz, every
$y\in S_t\setminus B_r(x)$ satisfies $|x-y|\ge\bar r$. Decomposing into the annuli
$\{2^{j}\bar r\le|x-y|<2^{j+1}\bar r\}$, $j\ge0$, and using Lemma~\ref{lem:distance}(c),
\[
  \int_{S_t\setminus B_r(x)}\frac{d\Hm(y)}{|x-y|^{N+2s}}
  \le\sum_{j\ge0}\frac{C_\Om(2^{j+1}\bar r)^{N-1}}{(2^{j}\bar r)^{N+2s}}
  =\frac{2^{N-1}C_\Om}{1-2^{-1-2s}}\,\bar r^{\,-1-2s},
\]
which proves \eqref{eq:layer}.
\end{proof}

\subsection{Estimates of the fractional Laplacian}
We first bound $(-\Delta)^s$ from above for nonnegative functions.

\begin{lemma}[Upper bound]\label{lem:upperfrac}
Let $x\in\RN$ and $r>0$, and let $V\in\Lone$ with $V\ge0$ a.e.\ in $\RN$ and $V$ of class $C^{2}$
in a neighbourhood of $x$. Assume that there are $K\ge0$ and $F\colon B_r(x)\to\mathbb{R}$ with
$V\ge F$ in $B_r(x)$, $V(x)=F(x)$ and
\begin{equation}\label{eq:semiconvex}
  2F(x)-F(x+z)-F(x-z)\le K|z|^{2}\qquad\text{for }|z|<r .
\end{equation}
Then
\begin{equation}\label{eq:upperfrac}
  (-\Delta)^s V(x)\le C_{N,s}\Bigl(r^{2-2s}\,K+r^{-2s}\,V(x)\Bigr),
\end{equation}
where $C_{N,s}$ depends only on $N$ and $s$.
\end{lemma}

\begin{proof}
We use \eqref{eq:split}. For $|z|<r$ the assumptions on $F$ give
\[
  2V(x)-V(x+z)-V(x-z)\le2F(x)-F(x+z)-F(x-z)\le K|z|^{2} ,
\]
and for $|z|\ge r$ we have $V(x)-V(x+z)\le V(x)$ for a.e.\ $z$. Integrating, we obtain
\eqref{eq:upperfrac} with
\[
  C_{N,s}=c_{N,s}\,|\mathbb{S}^{N-1}|\,\max\Bigl\{\frac{1}{2(2-2s)},\frac{1}{2s}\Bigr\}.\qedhere
\]
\end{proof}

If $F\in C^{2}(B_r(x))$, then \eqref{eq:semiconvex} holds with $K=\sup_{B_r(x)}|D^{2}F|$. For functions
shaped like the profile the convexity of $\ph$ gives a better constant, which does not involve
$\ph''$ and does not require \eqref{eq:phi2}.

\begin{lemma}\label{lem:convex}
Assume \eqref{eq:beta1}--\eqref{eq:beta3} and \eqref{eq:phi3}. Let $c\in(0,c_{\max}]$,
$\mu\in[0,\mu_\Om/8]$, $x\in\Gamma_{\mu_\Om/4}$, $F:=\ph(c(\dd+\mu))$ and $\varsigma:=c(\dd(x)+\mu)$. Then
\begin{equation}\label{eq:convex}
  2F(x)-F(x+z)-F(x-z)\le 2c\,\kappa_\Om\,|\ph'(\varsigma)|\,|z|^{2}
  \le 2c_{\max}\kappa_\Om\,\ph''(\varsigma)\,|z|^{2}\qquad\text{for }|z|<\dd(x)/2 .
\end{equation}
\end{lemma}

\begin{proof}
The ball $B_{\dd(x)/2}(x)$ is contained in $\Gamma_{3\mu_\Om/8}$, so $F$ is well defined there, and
$|D^{2}\dd|\le2\kappa_\Om$ gives $\dd(x+z)+\dd(x-z)-2\dd(x)\le2\kappa_\Om|z|^{2}$. Since $\ph$ is convex,
$\ph(\xi)\ge\ph(\varsigma)+\ph'(\varsigma)(\xi-\varsigma)$. We add these inequalities for
$\xi=c(\dd(x\pm z)+\mu)$ and use $\ph'(\varsigma)<0$ to get
\[
  F(x+z)+F(x-z)-2F(x)\ge c\,\ph'(\varsigma)\bigl(\dd(x+z)+\dd(x-z)-2\dd(x)\bigr)
  \ge -2c\,\kappa_\Om\,|\ph'(\varsigma)|\,|z|^{2} .
\]
The second inequality in \eqref{eq:convex} follows from \ref{P1}.
\end{proof}

The barriers of the next sections are built from the functions
\begin{equation}\label{eq:Wmu}
  W_{\mu}:=\ph\bigl(c\,(\dt-\mu)\bigr)\ \ \text{in }D_\mu,\qquad W_\mu:=0\ \ \text{in }\RN\setminus D_\mu,
\end{equation}
where $c\in(0,c_{\max}]$ and $\mu\in[0,\mu_\Om/8]$. Note that $D_\mu=\{\dt>\mu\}$ and that
$c(\dt-\mu)<\xi_*$ in $D_\mu$, by \eqref{eq:muOm} and \eqref{eq:dtbounds}.

\begin{lemma}[Lower bound]\label{lem:lowerfrac}
Assume the standing assumptions and let $c\in(0,c_{\max}]$. For every $\mu\in[0,\mu_\Om/8]$ we
have $W_\mu\in L^{1}(\RN)\cap C^{2}(D_\mu)$, with $\norm{W_\mu}_{L^{1}(\RN)}$ bounded independently
of $\mu$. Moreover there is $C_*>0$, independent of $\mu$, such that
\begin{equation}\label{eq:lowerfrac}
  (-\Delta)^s W_\mu(x)\ge -C_*\Bigl(\dd_\mu^{2-2s}\ph''(c\dd_\mu)+\dd_\mu^{-2s}\ph(c\dd_\mu)
  +\dd_\mu^{-1-2s}\Ip(c\dd_\mu)+1\Bigr)
\end{equation}
for $x\in D_\mu$ with $\dd_\mu:=\dd(x)-\mu<\mu_\Om/16$, and for every $r_0\in(0,\mu_\Om/16]$ there is $C_{r_0}$, independent of $\mu$, such that
$(-\Delta)^s W_\mu(x)\ge-C_{r_0}$ for $x\in D_\mu$ with $\dd(x)-\mu\ge r_0$.
\end{lemma}

\begin{proof}
We first show that $W_\mu$ is integrable, with a bound independent of $\mu$. We have
\[
  W_\mu=\ph\bigl(c(\dd-\mu)\bigr)\ \ \text{in }D_\mu\cap\Gamma_{\mu_\Om/4},\qquad
  W_\mu\le\ph\bigl(c(\mu_\Om/4-\mu)\bigr)\le\ph(c\mu_\Om/8)\ \ \text{in }D_{\mu_\Om/4}.
\]
By the coarea formula and the upper bound on $\Hm(S_t)$ in Lemma~\ref{lem:distance}(c),
\[
  \int_{\RN}W_\mu\,dy\le\frac{(3/2)^{N-1}\Hm(\pOm)}{c}\,\Ip(c\mu_\Om/4)+|\Om|\,\ph(c\mu_\Om/8),
\]
which is finite by \eqref{eq:phi1} and independent of $\mu$. Clearly $W_\mu\in C^{2}(D_\mu)$.

Next we prove \eqref{eq:lowerfrac}. Let $x\in D_\mu$ with $\dd_\mu=\dd(x)-\mu<\mu_\Om/16$,
and let $r:=\dd_\mu/2$. Every $y\in B_r(x)$ satisfies $\mu+\dd_\mu/2<\dd(y)<\mu+3\dd_\mu/2<\mu_\Om/4$,
hence $W_\mu(y)=\ph(c(\dd(y)-\mu))$ with $c(\dd(y)-\mu)\ge c\dd_\mu/2$. By \eqref{eq:localprofile},
\ref{P1}, \ref{P2} and the monotonicity of $\ph''$,
\[
  |D^{2}W_\mu(y)|\le(c^{2}+2c\kappa_\Om)\,\ph''(c\dd_\mu/2)\le C\,\ph''(c\dd_\mu)\qquad\text{for }y\in B_r(x).
\]
Hence the first integral in \eqref{eq:split} is bounded from below by $-C\dd_\mu^{2-2s}\ph''(c\dd_\mu)$.
Since $W_\mu\ge0$, the second integral is bounded from below by
\[
  -c_{N,s}\int_{\RN\setminus B_r(x)}\frac{W_\mu(y)}{|x-y|^{N+2s}}\,dy .
\]
On $D_\mu\cap\Gamma_{\mu_\Om/4}$ we apply Lemma~\ref{lem:layer} with
$h(t)=\ph(c(t-\mu))$ for $\mu<t<\mu_\Om/4$ and $h(t)=0$ otherwise. After the change of variables
$\tau=t-\mu$, and splitting the integral at $\tau=\dd_\mu/2$ and $\tau=3\dd_\mu/2$, we obtain the bound
\begin{multline*}
  C\Bigl(\dd_\mu^{-1-2s}\int_0^{\dd_\mu/2}\ph(c\tau)\,d\tau+\dd_\mu^{-2s}\ph(c\dd_\mu/2)
  +\ph(c\dd_\mu)\int_{3\dd_\mu/2}^{\infty}\frac{d\tau}{(\tau-\dd_\mu)^{1+2s}}\Bigr)\\
  \le C\bigl(\dd_\mu^{-1-2s}\Ip(c\dd_\mu)+\dd_\mu^{-2s}\ph(c\dd_\mu)\bigr),
\end{multline*}
where we used that $\ph$ is decreasing, $\int_0^{\dd_\mu/2}\ph(c\tau)\,d\tau=c^{-1}\Ip(c\dd_\mu/2)\le
c^{-1}\Ip(c\dd_\mu)$ and \ref{P2}. On $D_{\mu_\Om/4}$ we have
$W_\mu\le\ph(c\mu_\Om/8)$ and $|x-y|\ge\mu_\Om/4-\dd(x)\ge\mu_\Om/16$, so this part is bounded by a
constant. This proves \eqref{eq:lowerfrac}.

It remains to bound $(-\Delta)^sW_\mu$ away from $\{\dd=\mu\}$. If $\dd(x)-\mu\ge r_0$, we use
\eqref{eq:split} with $r=r_0/2$. For $y\in B_r(x)$ we have $\dd(y)\ge\mu+r_0/2$, hence
\[
  \dt(y)-\mu\ge \min\{r_0/2,\ \mu_\Om/4-\mu\}=r_0/2 .
\]
Since $\dt$ has bounded derivatives, $|D^{2}W_\mu|\le C_{r_0}$ in $B_r(x)$, and the second
integral is bounded from below by
\[
  -c_{N,s}\,(r_0/2)^{-N-2s}\,\norm{W_\mu}_{L^{1}(\RN)} .\qedhere
\]
\end{proof}

\begin{remark}\label{rem:phi2}
Condition \eqref{eq:phi2} is used in this paper only to bound $D^{2}W_\mu$ in the previous proof. If
$s<1/2$ it can be omitted in all our results. Indeed, let $\theta_2$ be given by Lemma~\ref{lem:BM}
with $k=2$. By the convexity of $\ph$,
\[
  \theta_2\,\xi\,|\ph'(\xi)|\le\ph\bigl((1-\theta_2)\xi\bigr)-\ph(\xi)\le2\ph(\xi)\qquad\text{for small }\xi .
\]
With the notation of the previous proof, this and the first inequality in \ref{P2} give
$|\nabla W_\mu|\le c\,|\ph'(c\dd_\mu/2)|\le C\dd_\mu^{-1}\ph(c\dd_\mu)$ in $B_{\dd_\mu/2}(x)$. The
first integral in \eqref{eq:split} with $r=\dd_\mu/2$ is then bounded from below by
\[
  -C\dd_\mu^{-1}\ph(c\dd_\mu)\int_{B_{\dd_\mu/2}}|z|^{1-N-2s}\,dz=-C\dd_\mu^{-2s}\ph(c\dd_\mu),
\]
because $2s<1$. Hence \eqref{eq:lowerfrac} holds without its first term and without
\eqref{eq:phi2}. For $s\ge1/2$ the last integral diverges.
\end{remark}

The last estimate controls the interaction of a subsolution with its own values near $\pOm$.

\begin{lemma}[Tail estimate]\label{lem:tail}
Assume the standing assumptions. Let $C_2\ge1$, $\mu_0\in(0,\mu_\Om/8]$, and let
$v\colon\RN\to[0,\infty)$ be measurable with $v\le C_2\,\ph(\dd)$ a.e.\ in $\Gamma_{\mu_0}$ and
$v\le\norm{g}_{\infty}$ a.e.\ in $\RN\setminus\Om$. For $\mu\in(0,\mu_0)$ and $x\in D_\mu$ put
\begin{equation}\label{eq:Emu}
  E_\mu(x):=c_{N,s}\int_{\RN\setminus D_\mu}\frac{v(y)}{|x-y|^{N+2s}}\,dy .
\end{equation}
There is $C>0$, depending also on $C_2$ but not on $v$ or $\mu$, such that
\begin{equation}\label{eq:tail}
  E_\mu(x)\le C\Bigl(d^{-1-2s}\,\Ip(d)
  +\bigl(\ph(\dd_\mu)+\norm{g}_\infty\bigr)\dd_\mu^{-2s}\Bigr)
\end{equation}
for $x\in D_\mu\cap\Gamma_{\mu_\Om/4}$, where $d:=\dd(x)$ and $\dd_\mu:=d-\mu$.
\end{lemma}

\begin{proof}
We have $d=\mu+\dd_\mu$. Since $|x-y|\ge d\ge\dd_\mu$ for $y\in\RN\setminus\Om$, the exterior part of
$E_\mu(x)$ is bounded by $C\norm{g}_\infty\dd_\mu^{-2s}$. The set $\Om\setminus D_\mu$ coincides with
$\Gamma_\mu$ up to the null set $S_\mu$, and $|x-y|\ge d-\dd(y)\ge\dd_\mu$ for $y\in\Gamma_\mu$. We
apply Lemma~\ref{lem:layer} with $r=\dd_\mu$, $h(t)=C_2\,\ph(t)$ for $t<\mu$ and $h(t)=0$
otherwise. Since
$\max\{\dd_\mu,|d-t|\}=d-t$ for $t<\mu$, we get
\[
  \int_{\Gamma_\mu}\frac{v(y)}{|x-y|^{N+2s}}\,dy\le C\int_0^{\mu}\frac{\ph(t)}{(d-t)^{1+2s}}\,dt .
\]
For $t\le d/2$ we have $d-t\ge d/2$, so this part is bounded by
$C\,d^{-1-2s}\,\Ip(d/2)\le C\,d^{-1-2s}\,\Ip(d)$. If $\mu>d/2$, the remaining part satisfies
\[
  \int_{d/2}^{\mu}\frac{\ph(t)}{(d-t)^{1+2s}}\,dt\le\ph(d/2)\,\frac{\dd_\mu^{-2s}}{2s}.
\]
By \ref{P2} and the monotonicity of $\ph$, $\ph(d/2)\le C\,\ph(d)\le C\,\ph(\dd_\mu)$, which gives
\eqref{eq:tail}.
\end{proof}

\section{Comparison and the Dirichlet problem}\label{sec:comparison}

We write
\[
  \Lc_0u:=-\operatorname{div}(A\nabla u)+a_s(-\Delta)^s u,
\]
so that $\Lc u=\Lc_0u+w\beta(u)$. The next comparison principle is the only form of the maximum
principle that we use.

\begin{lemma}[Comparison]\label{lem:comp}
Assume \eqref{eq:H1}--\eqref{eq:H3} and \eqref{eq:beta1}. Let $D\subseteq\Om$ be a bounded open set,
let $F\colon D\to\mathbb{R}$, and let $U,V\in\Lone$ be continuous and nonnegative in $D$. Assume
\begin{enumerate}[label=\textup{(\alph*)},leftmargin=2em]
\item $U\le V$ a.e.\ in $\RN\setminus D$,
\item $\limsup_{x\to x_0}(U-V)(x)\le0$ for every $x_0\in\partial D$,
\item at every point $x$ of the open set $D^{+}:=\{x\in D:\ U(x)>V(x)\}$, both $U$ and $V$ are of
  class $C^{2}$ in a neighbourhood of $x$, and $\Lc U(x)\le F(x)\le\Lc V(x)$.
\end{enumerate}
Then $U\le V$ in $D$. The same conclusion holds if $\beta$ is replaced by $t\mapsto\ell t$ with
$\ell\ge0$, and in that case the sign condition on $U$ and $V$ is not needed.
\end{lemma}

\begin{proof}
We first construct an auxiliary function. Let $R\ge1$ with $\Om\subset B_R$ and, for $k>0$,
put $h(y):=e^{ky_1}$ if $|y|<R+1$ and $h(y):=0$ otherwise. Then $h$ is bounded, nonnegative and
smooth in $\Om$. Let $x\in\Om$. Since $h$ is convex in $B_1(x)\subset B_{R+1}$, the first integral in
\eqref{eq:split} with $r=1$ is nonpositive, and the second one is at most
$h(x)\int_{\RN\setminus B_1}|z|^{-N-2s}dz$ because $h\ge0$. Together with \eqref{eq:H1} this gives
\[
  \Lc_0h(x)\le \bigl(-\lambda k^{2}+C\,k+C\,a^{*}\bigr)\,h(x)\qquad\text{for }x\in\Om ,
\]
with $C$ independent of $k$. We fix $k$ so large that $\Lc_0h<0$ in $\Om$.

Assume that $M:=\sup_D(U-V)>0$, where $M\le+\infty$. Fix $\eps>0$ with $2\eps\sup h<\min\{M,1\}$ and put
$Z:=U-V+\eps h$. By (a), $Z\le\eps\sup h$ a.e.\ in $\RN\setminus D$. By (b) and the compactness of
$\partial D$, there is an open set $\mathcal N\supset\partial D$ with $Z<2\eps\sup h<M$ in
$D\cap\mathcal N$. Since $h>0$ in $D$, we have $\sup_DZ\ge M$. Hence $\sup_DZ$ coincides with the
supremum of the continuous function $Z$ on the compact set
$\overline D\setminus\mathcal N\subset D$. In particular it is finite and attained at some $x_0\in D$, and
$Z\le Z(x_0)$ a.e.\ in $\RN$. Moreover $(U-V)(x_0)\ge M-\eps\sup h>0$, so $x_0\in D^{+}$ and $Z$ is of class
$C^{2}$ near $x_0$. Therefore $\nabla Z(x_0)=0$, $D^{2}Z(x_0)\le0$ and
\[
  -\operatorname{div}(A\nabla Z)(x_0)
  =-\operatorname{tr}\bigl(A(x_0)D^{2}Z(x_0)\bigr)-\sum_{i,j}\partial_iA_{ij}(x_0)\,\partial_jZ(x_0)\ge 0 .
\]
Since $U$, $V$ and $h$ belong to $\Lone$ and are of class $C^{2}$ near $x_0$, their fractional
Laplacians at $x_0$ are finite, and $(-\Delta)^sZ(x_0)\ge0$ because the integrand in
\eqref{eq:fraclap} is nonnegative a.e. As $a_s\ge0$, we get $\Lc_0Z(x_0)\ge0$, that is,
\[
  \Lc_0U(x_0)-\Lc_0V(x_0)\ge -\eps\,\Lc_0h(x_0)\ >\ 0 .
\]
On the other hand $\beta(U(x_0))\ge\beta(V(x_0))$, so (c) gives
\[
  \Lc_0U(x_0)-\Lc_0V(x_0)\le w(x_0)\bigl(\beta(V(x_0))-\beta(U(x_0))\bigr)\le 0 ,
\]
a contradiction. The linear case is identical.
\end{proof}

Condition (b) holds when $U$ and $V$ are continuous up to $\partial D$ with $U\le V$ there, and
also at points where $V\to+\infty$ while $U$ stays bounded from above.

The linear Dirichlet problem is solved by the theory of Mou and Zhang for second order
integro-differential equations whose ellipticity comes from the local part.

\begin{lemma}[Linear problem]\label{lem:linear}
Assume \eqref{eq:H1}--\eqref{eq:H3}. Let $O$ be a bounded domain of class $C^{2}$ with
$\overline O\subset\Om$, let $\ell\ge0$ and $\gamma\in(0,1)$, let $F\in C^{0,\gamma}(\overline O)$,
and let $G\colon\RN\setminus O\to\mathbb{R}$ be bounded and of class $C^{0,\gamma}$. Then the problem
\begin{equation}\label{eq:linear}
  \Lc_0u+\ell\,w\,u=F\quad\text{in }O,\qquad u=G\quad\text{in }\RN\setminus O,
\end{equation}
has a unique classical solution $u\in C^{2}(O)\cap C^{0,\gamma_0}(\RN)$, for some
$\gamma_0\in(0,1)$.
\end{lemma}

\begin{proof}
Let $b_j:=-\sum_i\partial_iA_{ij}$, so that
\[
  -\operatorname{div}(A\nabla u)=-\operatorname{tr}\bigl(AD^{2}u\bigr)+b\cdot\nabla u .
\]
Since the kernel is even,
\[
  a_s(x)(-\Delta)^s u(x)=-\int_{\RN}\bigl(u(x+z)-u(x)-\mathbf 1_{B_1}(z)\nabla u(x)\cdot z\bigr)\,N(x,z)\,dz,\qquad
  N(x,z):=\frac{c_{N,s}\,a_s(x)}{|z|^{N+2s}} .
\]
The kernel satisfies $0\le N(x,z)\le c_{N,s}a^{*}|z|^{-N-2s}$, the function
$x\mapsto\int\min\{1,|z|^{2}\}N(x,z)\,dz$ is a constant multiple of $a_s$, and the coefficients
$A$, $b$, $\ell w\ge0$ and $F$ are H\"older continuous in $\overline O$. Moreover, for every
$\sigma>0$,
\[
  |N(x,z)-N(x',z)|\le c_{N,s}\,\sigma^{-N-2s}\,|a_s(x)-a_s(x')|\qquad\text{for }|z|\ge\sigma ,
\]
so $N(\cdot,z)$ is uniformly continuous, uniformly in $|z|\ge\sigma$. These are the structural
conditions of \cite[Section~5]{MouZhang}, which only require $N\ge0$, so $a_s$ may
vanish. A bounded domain of class $C^{2}$ satisfies a uniform
exterior ball condition. Hence \cite[Theorems~5.2 and~5.3]{MouZhang} give a classical solution in $C^{2}(O)\cap C^{0,\gamma_0}(\RN)$, after reducing the H\"older
exponent of the data if necessary. Uniqueness among classical solutions follows from
Lemma~\ref{lem:comp} in its linear form, applied to both orderings of two solutions.
\end{proof}

We also need interior estimates that do not depend on the size of the solution near $\pOm$.

\begin{lemma}[Interior estimates]\label{lem:interior}
Assume \eqref{eq:H1} and \eqref{eq:H2}. Let $B_{4r}(z)$ be a ball with
$\overline{B_{4r}(z)}\subset\Om$, and let $u\in\Lone\cap C^{2}(B_{4r}(z))$ satisfy
$\Lc_0u=F$ in $B_{4r}(z)$. There are $\gamma\in(0,\alpha]$, depending only on the data, and
$C>0$, depending also on $r$ and $z$, such that
\begin{align}
  \norm{u}_{C^{1,\gamma}(B_{2r}(z))}&\le C\Bigl(\sup_{B_{4r}(z)}|u|+T(u)+\sup_{B_{4r}(z)}|F|\Bigr),\label{eq:C1a}\\
  \norm{u}_{C^{2,\gamma}(B_{r}(z))}&\le C\Bigl(\sup_{B_{4r}(z)}|u|+T(u)+\sup_{B_{4r}(z)}|F|+\norm{F}_{C^{0,\gamma}(B_{2r}(z))}\Bigr).\label{eq:C2a}
\end{align}
\end{lemma}

\begin{proof}
We write $B_t$ for $B_t(z)$, $t>0$. For \eqref{eq:C1a} let $v:=u\,\mathbf 1_{B_{3r}}$, which is
bounded. For $x\in B_{5r/2}$ we have $(-\Delta)^sv(x)=(-\Delta)^su(x)+R(x)$, where
\[
  R(x):=c_{N,s}\int_{\RN\setminus B_{3r}}\frac{u(y)}{|x-y|^{N+2s}}\,dy ,\qquad |R(x)|\le C\,T(u),
\]
because $|x-y|\ge r/2$ and $(1+|y|)/|x-y|$ is bounded for such $x$ and $y$. Thus $v$ is a
bounded classical solution, hence a viscosity solution, of $\Lc_0v=F+a_sR$ in $B_{5r/2}$, and
\cite[Corollary~4.2]{MouZhang} gives \eqref{eq:C1a}.

For \eqref{eq:C2a} let $\chi\in C^{\infty}_c(B_{2r})$ with $0\le\chi\le1$ and $\chi=1$ in
$B_{3r/2}$, and let $\tilde v:=\chi u$. Then $\tilde v\in C^{1,\gamma}(\RN)$, with norm controlled
by the right-hand side of \eqref{eq:C1a}. For $x\in B_{5r/4}$ we have
$(-\Delta)^s\tilde v(x)=(-\Delta)^su(x)+\tilde R(x)$, where
\[
  \tilde R(x):=c_{N,s}\int_{\RN}\frac{(1-\chi(y))\,u(y)}{|x-y|^{N+2s}}\,dy .
\]
Since $1-\chi$ vanishes in $B_{3r/2}$, we may differentiate under the integral sign, which
gives
\[
  \norm{\tilde R}_{C^{1}(B_{5r/4})}\le C\,T(u).
\]
Thus $\tilde v$ is a classical solution of $\Lc_0\tilde v=F+a_s\tilde R$ in $B_{5r/4}$ with a
H\"older continuous right-hand side, and the
interior Schauder estimate \cite[Theorem~5.1]{MouZhang}, which involves the norm of $\tilde v$ in
$C^{0,\gamma}(\RN)$, gives \eqref{eq:C2a}.
\end{proof}

We now solve the semilinear problem with bounded exterior data below a given supersolution.

\begin{lemma}[Semilinear problem]\label{lem:dirichlet}
Assume \eqref{eq:H1}--\eqref{eq:H3} and \eqref{eq:beta1}. Let $O$ be a bounded domain of class $C^{2}$
with $\overline O\subset\Om$, let $f\in C^{0,\alpha}(\overline O)$ with $f\ge0$, and let
$G\colon\RN\setminus O\to[0,\infty)$ be bounded and of class $C^{0,\alpha}$. Assume that there is a
nonnegative $U\in\Lone\cap C^{2}(\Om)$ such that $\Lc U\ge f$ in $O$ and $U\ge G$ in
$\RN\setminus O$. Then there is a classical solution $u\in C^{2}(O)$ of
\begin{equation}\label{eq:dirichlet}
  \Lc u=f\quad\text{in }O,\qquad u=G\quad\text{in }\RN\setminus O,
\end{equation}
such that $0\le u\le U$ in $\RN$ and $\liminf_{x\to x_0}u(x)\ge G(x_0)$ for every
$x_0\in\partial O$.
\end{lemma}

\begin{proof}
Since $U\in C^{2}(\Om)$ and $\overline O$ is a compact subset of $\Om$, the function $U$ is
continuous in $\overline O$ and $M:=\max_{\overline O}U$ is finite. Let $\ell$ be a Lipschitz
constant of $\beta$ on $[0,M]$, so that $t\mapsto\ell t-\beta(t)$ is nondecreasing on $[0,M]$.

We construct $u$ by a monotone iteration. Put $u_0:=0$ and, for $j\ge1$, let $u_j$ be the solution given
by Lemma~\ref{lem:linear} of
\begin{equation}\label{eq:iteration}
  \Lc_0u_j+\ell wu_j=f+w\bigl(\ell u_{j-1}-\beta(u_{j-1})\bigr)\quad\text{in }O,\qquad u_j=G\quad\text{in }\RN\setminus O .
\end{equation}
We show by induction that $u_j$ is well defined, $u_j\in C^{2}(O)\cap C^{0,\gamma_j}(\RN)$ for
some $\gamma_j\in(0,1)$, and
\begin{equation}\label{eq:monotone}
  0=u_0\le u_1\le\cdots\le u_j\le U\qquad\text{in }\RN .
\end{equation}
Assume this for $u_{j-1}$. Since $0\le u_{j-1}\le M$ in $\overline O$ and $u_{j-1}$ is H\"older
continuous, the right-hand side of \eqref{eq:iteration} is H\"older continuous in $\overline O$, and
Lemma~\ref{lem:linear} gives $u_j$. The exponent $\gamma_j$ may depend on $j$, which is
harmless because the passage to the limit below only uses interior estimates. For $j=1$ we have $\Lc_0u_0+\ell wu_0=0\le f=\Lc_0u_1+\ell wu_1$
in $O$, because $\beta(0)=0$. For $j\ge2$, the monotonicity of $\ell t-\beta(t)$ and
$u_{j-2}\le u_{j-1}$ give
\[
  \Lc_0u_{j-1}+\ell wu_{j-1}=f+w\bigl(\ell u_{j-2}-\beta(u_{j-2})\bigr)\le f+w\bigl(\ell u_{j-1}-\beta(u_{j-1})\bigr)=\Lc_0u_j+\ell wu_j
\]
in $O$. In both cases the two functions are continuous in $\RN$ and $u_{j-1}\le u_j$ outside $O$,
so Lemma~\ref{lem:comp} in its linear form gives $u_{j-1}\le u_j$. Next, since
$u_{j-1}\le U\le M$ in $O$ and $\Lc U\ge f$,
\[
  \Lc_0U+\ell wU\ge f+w\bigl(\ell U-\beta(U)\bigr)\ge f+w\bigl(\ell u_{j-1}-\beta(u_{j-1})\bigr)=\Lc_0u_j+\ell wu_j
  \qquad\text{in }O .
\]
Moreover $u_j=G\le U$ outside $O$, and $U$ and $u_j$ are continuous in $\overline O$, so
Lemma~\ref{lem:comp} gives $u_j\le U$. This proves \eqref{eq:monotone}.

We now pass to the limit. Let $u:=\lim_j u_j$, which exists pointwise in $\RN$,
satisfies $0\le u\le U$ and equals $G$ outside $O$. Let $\overline{B_{4r}(z)}\subset O$. Since
$0\le u_j\le\max\{M,\norm{G}_\infty\}$, the quantities $\sup|u_j|$ and $T(u_j)$ are bounded
uniformly in $j$, and so are the right-hand sides of $\Lc_0u_j=F_j$, where
\[
  F_j:=f+w\bigl(\ell u_{j-1}-\beta(u_{j-1})\bigr)-\ell wu_j .
\]
By \eqref{eq:C1a}, the sequence $\{u_j\}$ is bounded in $C^{1,\gamma}(B_{2r}(z))$, so $\{F_j\}$ is
bounded in $C^{0,\gamma}(B_{2r}(z))$, and \eqref{eq:C2a} bounds $\{u_j\}$ in
$C^{2,\gamma}(B_r(z))$. By the Arzel\`a--Ascoli theorem and the monotonicity of the sequence,
$u_j\to u$ in $C^{2}(B_r(z))$. In \eqref{eq:split} with this radius $r$, the first integral converges
by the $C^{2}$ convergence and the second one by dominated convergence. Passing to the limit in
\eqref{eq:iteration} we obtain $\Lc u=f$ in $O$. Finally $u\ge u_1$, $u_1$ is continuous in $\RN$
and $u_1=G$ on $\partial O$, which gives the last assertion.
\end{proof}

\section{Existence of admissible large solutions}\label{sec:existence}

In this section we assume the standing assumptions and prove Theorem~\ref{thm:existence}(a).
We first construct a supersolution that blows up at $\pOm$.

\begin{lemma}[Global supersolution]\label{lem:super}
Assume the standing assumptions, and let $f\in C(\Om)$ satisfy \eqref{eq:Fplus} for some
$\eta\in[0,1)$. Let $\tau\in(0,1-\eta)$ and $c':=\sqrt{\tau\thmin}$. There is $K_U\ge\norm{g}_\infty$
such that the function
\begin{equation}\label{eq:U}
  U:=\ph\bigl(c'\dt\bigr)+K_U\ \ \text{in }\Om,\qquad U:=g\ \ \text{in }\RN\setminus\Om,
\end{equation}
belongs to $\Lone\cap C^{2}(\Om)$ and satisfies $\Lc U\ge f$ in $\Om$.
\end{lemma}

\begin{proof}
We have
\[
  U=W_0+K_U\mathbf 1_\Om+g\mathbf 1_{\RN\setminus\Om},
\]
with $W_0$ as in \eqref{eq:Wmu} for $c=c'$ and $\mu=0$, so $U\in\Lone\cap C^{2}(\Om)$ by Lemma~\ref{lem:lowerfrac}. For $x\in\Om$,
\[
  (-\Delta)^s\bigl(K_U\mathbf 1_\Om+g\mathbf 1_{\RN\setminus\Om}\bigr)(x)
  =c_{N,s}\int_{\RN\setminus\Om}\frac{K_U-g(y)}{|x-y|^{N+2s}}\,dy\ge 0 ,
\]
and therefore $(-\Delta)^sU\ge(-\Delta)^sW_0$ in $\Om$. We set
\begin{equation}\label{eq:m}
  m:=\tfrac12\thmin(1-\eta-\tau)>0 ,
\end{equation}
and we fix $\eps_1>0$ so small that $(\thmin-\eps_1)(1-\eta-\eps_1)-\tau\thmin\ge m$.

We first verify the inequality near $\pOm$. Let $\mu_1\in(0,\mu_\Om/16]$, to be chosen, let
$x\in\Gamma_{\mu_1}$, and put $\sigma:=c'\dd(x)$. By \eqref{eq:localprofile},
\[
  -\operatorname{div}\bigl(A\nabla\ph(c'\dd)\bigr)\ge -c'^{2}a\,\ph''(\sigma)-c'M_\Om|\ph'(\sigma)| .
\]
Moreover $\beta(U(x))\ge\beta(\ph(\sigma))=\ph''(\sigma)$. Using \eqref{eq:lowerfrac} with
$\mu=0$, so that $\dd_\mu=\dd(x)$, we obtain
\begin{multline}\label{eq:bracketU}
  \Lc U-f\ge\ph''(\sigma)\Bigl[w-c'^{2}a-\frac{f}{\ph''(\sigma)}-c'M_\Om\frac{|\ph'(\sigma)|}{\ph''(\sigma)}\\
  -a^{*}C_*\Bigl(\dd^{2-2s}+\frac{\ph(\sigma)}{\dd^{2s}\ph''(\sigma)}
  +\frac{\Ip(\sigma)}{\dd^{1+2s}\ph''(\sigma)}+\frac{1}{\ph''(\sigma)}\Bigr)\Bigr].
\end{multline}
Since $c'<\sqrt{(1-\eta)\thmin}$ and $\ph''$ is nonincreasing,
$\ph''(\sigma)\ge\beta(\ph(\sqrt{(1-\eta)\thmin}\,\dd))$. By \eqref{eq:Fplus} and
\eqref{eq:thetaclose}, if $\mu_1$ is small then $f(x)\le(\eta+\eps_1)w(x)\,\ph''(\sigma)$ and
$w/a\ge\thmin-\eps_1$ in $\Gamma_{\mu_1}$. The first inequality is trivial where $f(x)\le0$. Hence
\[
  w-c'^{2}a-\frac{f}{\ph''(\sigma)}\ge a\Bigl[\bigl(\thmin-\eps_1\bigr)\bigl(1-\eta-\eps_1\bigr)-\tau\thmin\Bigr]
  \ge \lambda\,m .
\]
The remaining terms in \eqref{eq:bracketU} tend to $0$ uniformly as $\mu_1\to0$. Indeed
$|\ph'(\sigma)|/\ph''(\sigma)\to0$ by \eqref{eq:ratio0}, $\dd^{2-2s}\to0$, $1/\ph''(\sigma)\to0$, and
\[
  \frac{\ph(\sigma)}{\dd^{2s}\ph''(\sigma)}\le c'^{2s}\omega(c'\mu_1),\qquad
  \frac{\Ip(\sigma)}{\dd^{1+2s}\ph''(\sigma)}\le c'^{1+2s}\omega_1(c'\mu_1)
\]
by \ref{P3} and \ref{P4}. We choose $\mu_1$ so that these terms are at most $\lambda m/2$, and then
$\Lc U\ge f$ in $\Gamma_{\mu_1}$.

We now consider the region away from $\pOm$. In $\overline{D_{\mu_1}}\cap\Om$ the function $\ph(c'\dt)$ has bounded
derivatives up to order two, and by Lemma~\ref{lem:lowerfrac} with $r_0=\mu_1$ we have
$(-\Delta)^sW_0\ge-C_{\mu_1}$. These bounds do not depend on $K_U$. Since $\beta(U)\ge\beta(K_U)$
and $f$ is bounded in the compact set $\overline{D_{\mu_1}}$, we may choose $K_U\ge\norm{g}_\infty$
so large that $\Lc U\ge f$ in $\overline{D_{\mu_1}}$.
\end{proof}

Next we construct a subsolution near $\pOm$. Let
\begin{equation}\label{eq:i}
  c_L:=\sqrt{2\thmax},\qquad \Xi:=\Bigl(\ph\bigl(c_L\dt\bigr)-\ph(c_L\mu_2)\Bigr)^{+}\ \ \text{in }\Om,
  \qquad \Xi:=0\ \ \text{in }\RN\setminus\Om ,
\end{equation}
where $\mu_2\in(0,\mu_\Om/16]$ is given by the next lemma. Note that $\Xi=0$ in $D_{\mu_2}$ and
$\Xi=\ph(c_L\dd)-\ph(c_L\mu_2)>0$ in $\Gamma_{\mu_2}$.

\begin{lemma}[Subsolution near the boundary]\label{lem:sub}
Assume the standing assumptions. There is $\mu_2\in(0,\mu_\Om/16]$ with the following property.
Let $x\in\Gamma_{\mu_2}$ and let $V\in\Lone$ with $V\ge0$ a.e.\ in $\RN$ and $V=\Xi$ in
$B_{\dd(x)/2}(x)$. Then
\begin{equation}\label{eq:subineq}
  -\operatorname{div}\bigl(A\nabla\Xi\bigr)(x)+a_s(x)(-\Delta)^sV(x)+w(x)\,\beta\bigl(\Xi(x)\bigr)\le0 .
\end{equation}
\end{lemma}

\begin{proof}
Let $\varsigma:=c_L\dd(x)$ and $F:=\ph(c_L\dd)-\ph(c_L\mu_2)$ in
$B_{\dd(x)/2}(x)\subset\Gamma_{\mu_\Om/4}$. Then $V=F^{+}\ge F$ in this ball, $V(x)=F(x)>0$, and
$V$ is of class $C^{2}$ near $x$. By \eqref{eq:convex} with $\mu=0$, condition \eqref{eq:semiconvex} holds with
$K=C\ph''(\varsigma)$ and $r=\dd(x)/2$. Lemma~\ref{lem:upperfrac} with $r=\dd(x)/2$
and $V(x)\le\ph(\varsigma)$ gives
\[
  (-\Delta)^sV(x)\le C_3\bigl(\dd^{2-2s}\ph''(\varsigma)+\dd^{-2s}\ph(\varsigma)\bigr).
\]
By \eqref{eq:localprofile} and \eqref{eq:profileODE}, at the point $x$,
\[
  -\operatorname{div}(A\nabla\Xi)\le-c_L^{2}a\,\ph''(\varsigma)+c_LM_\Om|\ph'(\varsigma)|,\qquad
  \beta(\Xi)\le\beta(\ph(\varsigma))=\ph''(\varsigma).
\]
Since $a\ge\lambda$, the left-hand side of \eqref{eq:subineq} is bounded by
\[
  a\,\ph''(\varsigma)\Bigl[\frac wa-2\thmax+\frac{c_LM_\Om}{\lambda}\frac{|\ph'(\varsigma)|}{\ph''(\varsigma)}
  +\frac{a^{*}C_3}{\lambda}\Bigl(\dd^{2-2s}+c_L^{2s}\omega(\varsigma)\Bigr)\Bigr].
\]
By \eqref{eq:thetaclose}, $w/a\le3\thmax/2$ in $\Gamma_{\mu}$ for small $\mu$. Choosing $\mu_2$ so
small that, in addition, the last two terms are at most $\thmax/2$ in $\Gamma_{\mu_2}$, which is
possible by \eqref{eq:ratio0} and \ref{P3}, we obtain \eqref{eq:subineq}.
\end{proof}

\begin{proof}[Proof of Theorem~\ref{thm:existence}\textup{(a)}]
Fix $\tau:=(1-\eta)/2$ and let $U$ and $K_U$ be given by Lemma~\ref{lem:super}. Since
$c'=\sqrt{\tau\thmin}<c_L$ and $\ph$ is decreasing, $\Xi\le\ph(c_L\dd)\le\ph(c'\dd)\le U$ in
$\Gamma_{\mu_2}$, hence $\Xi\le U$ in $\RN$.

We first solve approximate problems in inner domains. For $k\in\mathbb{N}$ with $1/k<\mu_2/2$ let
$\Om_k:=D_{1/k}$, a domain of class $C^{2}$ with $\overline{\Om_k}\subset\Om$. Fix
$\chi\in C^{\infty}(\mathbb{R})$ with $0\le\chi\le1$, $\chi=0$ on $(-\infty,1/4]$ and $\chi=1$ on
$[1/2,\infty)$. We define $G_k$ in $\RN\setminus\Om_k$ by $G_k:=g$ in $\RN\setminus\Om$ and
\[
  G_k:=\chi(k\dd)\,\Xi+\bigl(1-\chi(k\dd)\bigr)\,g\circ\pi\qquad\text{in }\{0<\dd\le1/k\}.
\]
The function $\chi(k\dd)\Xi$, extended by zero outside $\Om$, is Lipschitz in $\RN$, because it
vanishes where $\dd\le1/(4k)$ and $\Xi$ is Lipschitz in $\{\dd\ge1/(4k)\}$. The function $g\circ\pi$
is H\"older continuous in $\overline{\Gamma_{\mu_\Om}}$ by Lemma~\ref{lem:distance}(b), and it equals
$g$ on $\pOm$. Hence $G_k$ is bounded and H\"older continuous in each of the closed sets
$\{0\le\dd\le1/k\}$ and $\RN\setminus\Om$. It is H\"older continuous in their union
$\RN\setminus\Om_k$, because for $x$ in the first set and $y$ in the second one, the segment
$[x,y]$ meets $\pOm$ at a point $\bar z$ with $|x-\bar z|,|\bar z-y|\le|x-y|$. Moreover $G_k\ge0$,
$G_k=\Xi$ in $\{1/(2k)\le\dd\le1/k\}$, and $G_k\le\max\{\Xi,\norm{g}_\infty\}\le U$ in
$\RN\setminus\Om_k$.

By Lemma~\ref{lem:dirichlet} with $O=\Om_k$ and $G=G_k$, there is a classical solution
$u_k\in C^{2}(\Om_k)$ of $\Lc u_k=f$ in $\Om_k$, $u_k=G_k$ in $\RN\setminus\Om_k$, with
$0\le u_k\le U$ in $\RN$ and $\liminf_{x\to x_0}u_k(x)\ge G_k(x_0)$ for $x_0\in\partial\Om_k$.

Next we show that the subsolution $\Xi$ stays below $u_k$. Let $\Xi_k:=\chi(k\dd)\Xi$ in $\Gamma_{1/(2k)}$ and $\Xi_k:=\Xi$
elsewhere. Then $\Xi_k\ge0$ and $\Xi_k=\Xi$ in $D_{1/(2k)}$. We check that $\Xi_k\le G_k=u_k$ in
$\RN\setminus\Om_k$. Outside $\Om$ we have $\Xi_k=0\le g=G_k$. In
$\{1/(2k)\le\dd\le1/k\}$ we have $\Xi_k=\Xi=G_k$. In $\Gamma_{1/(2k)}$ we have $g\circ\pi\ge0$ by
\eqref{eq:H4}, and therefore
\[
  \Xi_k=\chi(k\dd)\,\Xi\le\chi(k\dd)\,\Xi+\bigl(1-\chi(k\dd)\bigr)\,g\circ\pi=G_k .
\]
We apply Lemma~\ref{lem:comp} in $D=\Om_k$ to $\Xi_k$ and $u_k$, with $F=f$.
Condition (a) holds. Condition (b) holds because $\Xi$ is continuous and $\liminf u_k\ge G_k=\Xi$
on $\partial\Om_k$. If $x\in\Om_k$ and $\Xi_k(x)>u_k(x)\ge0$, then $x\in\Gamma_{\mu_2}$, the
function $\Xi_k=\Xi$ is of class $C^{2}$ near $x$, and $\Xi_k=\Xi$ in
$B_{\dd(x)/2}(x)\subset D_{1/(2k)}$. Lemma~\ref{lem:sub} with $V=\Xi_k$ gives
$\Lc\Xi_k(x)\le0\le f(x)$, so condition (c) holds. Hence $\Xi\le u_k$ in $\Om_k$.

We now let $k\to\infty$. Let $\overline{B_{4r}(z)}\subset\Om$. For $k$ large,
$B_{4r}(z)\subset\Om_k$, $0\le u_k\le U$ in $\RN$, $T(u_k)\le T(U)$, and $f-w\beta(u_k)$ is
bounded in $B_{4r}(z)$ independently of $k$. Applying Lemma~\ref{lem:interior} to
$\Lc_0u_k=f-w\beta(u_k)$, first \eqref{eq:C1a} and then \eqref{eq:C2a}, we obtain that $\{u_k\}$ is
bounded in $C^{2,\gamma}(B_r(z))$. By a diagonal argument over a countable family of balls
covering $\Om$, a subsequence converges in $C^{2}_{\mathrm{loc}}(\Om)$ to a function $u$, and we set
$u:=g$ in $\RN\setminus\Om$. Then $u_k\to u$ a.e.\ in $\RN$, $0\le u\le U$ and $\Xi\le u$. For
$x\in\Om$ we pass to the limit in \eqref{eq:split}, the second integral by dominated convergence
with the integrable bound $U+\norm{g}_\infty$. Hence $u$ is a classical solution of \eqref{eq:main}
which satisfies \eqref{eq:ext}.

Finally we check that $u$ blows up at $\pOm$ and that it is admissible. In $\Gamma_{\mu_2}$ we have $u\ge\Xi=\ph(c_L\dd)-\ph(c_L\mu_2)$, so
\eqref{eq:bc} holds. In $\Gamma_{\mu_\Om/4}$ we have $u\le\ph(c'\dd)+K_U$. By \ref{P2} if $c'<1$, and by the
monotonicity of $\ph$ if $c'\ge1$, we have $\ph(c'\dd)\le C\ph(\dd)$ near $\pOm$. Since
$\ph(\dd)\to+\infty$, \eqref{eq:admissible} holds. Thus $u\in\Acl$.
\end{proof}

\section{Upper and lower estimates of the blow-up rate}\label{sec:asymptotics}

\subsection{The upper estimate}
We compare a truncation of the subsolution with barriers that blow up on $\{\dd=\mu\}$, and then
we let $\mu\to0$.

\begin{proof}[Proof of Theorem~\ref{thm:twosided}\textup{(i)}]
By \eqref{eq:admissible} there are $C_2\ge1$ and $\mu_0\in(0,\mu_\Om/8]$ with
$v\le C_2\,\ph(\dd)$ in $\Gamma_{\mu_0}$. Fix $\tau\in(0,1-\eta)$, $c':=\sqrt{\tau\thmin}$, and let $m$ and
$\eps_1$ be as in \eqref{eq:m}. Let $\mu_1\in(0,\mu_0)$ with $\mu_1\le\mu_\Om/32$, to be chosen, and let
$\mu\in(0,\mu_1/2]$. In $D_\mu$ we compare the truncation $\tilde v:=v\mathbf 1_{D_\mu}$ with the
barrier
\begin{equation}\label{eq:Psi}
  \Psi_\mu:=\ph\bigl(c'(\dt-\mu)\bigr)+K_3\ \ \text{in }D_\mu,\qquad \Psi_\mu:=0\ \ \text{in }\RN\setminus D_\mu ,
\end{equation}
where $K_3\ge0$ will be chosen independently of $\mu$.

We first write the equation satisfied by the truncation. For $x\in D_\mu$,
\[
  (-\Delta)^s\tilde v(x)=c_{N,s}\,\PV\!\int_{\RN}\frac{v(x)-v(y)\mathbf 1_{D_\mu}(y)}{|x-y|^{N+2s}}\,dy=(-\Delta)^sv(x)+E_\mu(x),
\]
with $E_\mu$ as in \eqref{eq:Emu}. Hence $\Lc\tilde v\le f+a_sE_\mu$ in $D_\mu$.

Next we show that $\Psi_\mu$ is a supersolution of the truncated problem near $\{\dd=\mu\}$. We
have $\Psi_\mu=W_\mu+K_3\mathbf 1_{D_\mu}$, with
$W_\mu$ as in \eqref{eq:Wmu} for $c=c'$, and $(-\Delta)^s(K_3\mathbf 1_{D_\mu})\ge0$ in $D_\mu$. Let
$x\in D_\mu$ with $\dd_\mu:=\dd(x)-\mu<\mu_1$, and put $d:=\dd(x)$ and $\sigma:=c'\dd_\mu$. Note that
$d<2\mu_1$. As
in Lemma~\ref{lem:super}, using \eqref{eq:lowerfrac} and \eqref{eq:tail}, we get
\begin{multline}\label{eq:bracketPsi}
  \Lc\Psi_\mu-f-a_sE_\mu\ge \ph''(\sigma)\Bigl[w-c'^{2}a-\frac{f}{\ph''(\sigma)}-c'M_\Om\frac{|\ph'(\sigma)|}{\ph''(\sigma)}\\
  -a^{*}C_*\Bigl(\dd_\mu^{2-2s}+\frac{\ph(\sigma)}{\dd_\mu^{2s}\ph''(\sigma)}
  +\frac{\Ip(\sigma)}{\dd_\mu^{1+2s}\ph''(\sigma)}+\frac{1}{\ph''(\sigma)}\Bigr)\\
  -a^{*}C\Bigl(\frac{\ph(\dd_\mu)+\norm{g}_\infty}{\dd_\mu^{2s}\ph''(\sigma)}
  +\frac{\Ip(d)}{d^{1+2s}\ph''(\sigma)}\Bigr)\Bigr].
\end{multline}
Since $\sigma\le c'\dd(x)<\sqrt{(1-\eta)\thmin}\,\dd(x)$ and $\ph''$ is nonincreasing,
\[
  \ph''(\sigma)\ge \beta\bigl(\ph(\sqrt{(1-\eta)\thmin}\,\dd(x))\bigr),
\]
and as in the proof of Lemma~\ref{lem:super} near $\pOm$, the first three terms in the bracket are at least $\lambda m$ if $\mu_1$ is
small. By \ref{P2} and the monotonicity of $\ph$, $\ph(\dd_\mu)\le C\ph(\sigma)$. Put
$d':=\max\{1,c'\}\,d$. Then $d\le d'\le2c_{\max}\mu_1$ and $\sigma\le c'd\le d'$, so
$\Ip(d)\le\Ip(d')$ and $\ph''(\sigma)\ge\ph''(d')$, and by \ref{P4}
\[
  \frac{\Ip(d)}{d^{1+2s}\ph''(\sigma)}\le C\,\frac{\Ip(d')}{(d')^{1+2s}\,\ph''(d')}
  \le C\,\omega_1(2c_{\max}\mu_1).
\]
Therefore each remaining term is bounded by a constant times one of the quantities
\[
  \frac{|\ph'(\sigma)|}{\ph''(\sigma)},\qquad \dd_\mu^{2-2s},\qquad
  \omega(c'\mu_1),\qquad \omega_1(c'\mu_1),\qquad \omega_1(2c_{\max}\mu_1),\qquad
  \frac{1}{\sigma^{2s}\ph''(\sigma)},
\]
all of which tend to $0$ as $\mu_1\to0$, uniformly in $\mu$, by \eqref{eq:ratio0}, \ref{P3} and
\ref{P4}. We
fix $\mu_1$ so small that the bracket is positive. Thus $\Lc\Psi_\mu\ge f+a_sE_\mu$ at every
$x\in D_\mu$ with $\dd(x)-\mu<\mu_1$.

We now check the same inequality away from $\{\dd=\mu\}$. Let $x\in D_\mu$ with $\dd(x)-\mu\ge\mu_1$. In a
neighbourhood of $x$ we have $\dt-\mu\ge\mu_1/2$, so the local part of $\Lc\Psi_\mu(x)$ is bounded
by a constant independent of $\mu$ and $K_3$. By Lemma~\ref{lem:lowerfrac},
$(-\Delta)^s\Psi_\mu(x)\ge-C_{\mu_1}$. Since $|x-y|\ge\mu_1$ for $y\in\RN\setminus D_\mu$ and
$v\in\Lone$, we have
\[
  E_\mu(x)\le C(\mu_1)\bigl(\norm{v}_{L^{1}(\Om)}+\norm{g}_\infty\bigr).
\]
Finally
$f$ is bounded in $\overline{D_{\mu_1}}$ and $\beta(\Psi_\mu)\ge\beta(K_3)$. Choosing $K_3$ large,
independently of $\mu$, we get $\Lc\Psi_\mu\ge f+a_sE_\mu$ also at these points.

We can now compare $\tilde v$ with $\Psi_\mu$. We apply Lemma~\ref{lem:comp} in $D=D_\mu$ to $\tilde v$ and $\Psi_\mu$,
with $F=f+a_sE_\mu$. Both functions vanish outside $D_\mu$. Since $\mu\le\mu_1/2<\mu_\Om/4$ and
$\dt=\dd$ in $\Gamma_{\mu_\Om/4}$, we have $\Psi_\mu=\ph(c'(\dd-\mu))+K_3$ near $\{\dd=\mu\}$.
Hence, as $x$ approaches $\{\dd=\mu\}$ from $D_\mu$, $\Psi_\mu(x)\to+\infty$, while $\tilde v=v$
stays bounded, because $v$ is continuous in $\Om$ and $\{\dd=\mu\}$ is a compact subset of $\Om$. Both functions are of class
$C^{2}$ in $D_\mu$, and $\Lc\tilde v\le F\le\Lc\Psi_\mu$ there by the previous estimates. Hence
\[
  v(x)\le\ph\bigl(c'(\dd(x)-\mu)\bigr)+K_3\qquad\text{for }\mu<\dd(x)<\mu_\Om/4 .
\]
Letting $\mu\to0$ we obtain
\begin{equation}\label{eq:upperK3}
  v\le\ph(c'\dd)+K_3\qquad\text{in }\Gamma_{\mu_\Om/4} .
\end{equation}

To conclude, we let $c'$ approach $\sqrt{(1-\eta)\thmin}$. Let $k>1$ and let $\theta_k$ be given by Lemma~\ref{lem:BM}.
Choose $\tau<1-\eta$ with $\theta:=1-\sqrt{\tau/(1-\eta)}\le\theta_k$. Then
$c'\dd=(1-\theta)\sqrt{(1-\eta)\thmin}\,\dd$, and \eqref{eq:BM} gives
\[
  \ph(c'\dd)\le k\,\ph\bigl(\sqrt{(1-\eta)\thmin}\,\dd\bigr)\qquad\text{for small }\dd .
\]
Dividing \eqref{eq:upperK3} by $\ph(\sqrt{(1-\eta)\thmin}\,\dd)$, which tends to $+\infty$, we see that the upper limit in
\eqref{eq:upper-concl} is at most $k$. Since $k>1$ is arbitrary, \eqref{eq:upper-concl}
follows.
\end{proof}

\subsection{The lower estimate}
Throughout this subsection we assume \eqref{eq:H1}--\eqref{eq:H3},
\eqref{eq:beta1}--\eqref{eq:beta3} and \eqref{eq:phi3}. By
Lemma~\ref{lem:profile}, properties \ref{P1}, \ref{P3} and the first inequality in
\ref{P2} are available, and the
results of Sections~\ref{sec:nonlocal} and~\ref{sec:comparison} that we use below, namely
Lemmas~\ref{lem:distance}, \ref{lem:upperfrac}, \ref{lem:convex} and~\ref{lem:comp}, do not involve
\eqref{eq:phi1} or \eqref{eq:phi2}.

The barriers for the lower estimate are bounded in $\Om$ and vanish outside $\Om$. This jump
produces a large positive contribution to their fractional Laplacian in a thin layer near $\pOm$.
We compensate it with a concave function of $\dd$, whose local part is large and negative in that
layer. The construction is carried out in Lemma~\ref{lem:lowerbarrier}, and the proof of
Theorem~\ref{thm:twosided}(ii) is given after it. Let
\begin{equation}\label{eq:hermite}
  p(\tau):=1-s\tau+(2s-3)\tau^{2}+(2-s)\tau^{3},\qquad \tau\in[0,1],
\end{equation}
and define $\tilde\zeta\colon[0,\infty)\to[0,\infty)$ by
\begin{equation}\label{eq:rhotilde}
  \tilde\zeta(t):=
  \begin{cases}
    t^{1-s} & \text{if }0\le t\le1,\\[2pt]
    1+(1-s)\displaystyle\int_0^{t-1}p(r)\,dr & \text{if }1<t\le2,\\[2pt]
    \tilde\zeta(2) & \text{if }t>2 .
  \end{cases}
\end{equation}

\begin{lemma}[A concave corrector]\label{lem:corrector}
The function $\tilde\zeta$ is continuous in $[0,\infty)$, of class $C^{2}$ in $(0,\infty)$,
nondecreasing and concave. Moreover $\tilde\zeta\le2$, $\tilde\zeta'=\tilde\zeta''=0$ in
$[2,\infty)$, and
\begin{equation}\label{eq:rhobounds}
  0\le\tilde\zeta'(t)\le C_\zeta\,t^{-s},\qquad |\tilde\zeta''(t)|\le C_\zeta\,t^{-1-s}\qquad\text{for }t>0,
\end{equation}
with $C_\zeta:=16$.
\end{lemma}

\begin{proof}
A direct computation gives
\[
  p'(\tau)=-s+2(2s-3)\tau+3(2-s)\tau^{2},\qquad p(0)=1,\quad p'(0)=-s,\quad p(1)=p'(1)=0 .
\]
Hence the one-sided derivatives of $\tilde\zeta$ of order one and two coincide at $t=1$, where they
equal $1-s$ and $-s(1-s)$, and at $t=2$, where they vanish. Thus $\tilde\zeta\in C^{2}(0,\infty)$.
The function $p'$ is a convex quadratic polynomial, so $p'\le\max\{p'(0),p'(1)\}=0$ in $[0,1]$.
Its minimum over $\mathbb{R}$ equals
\[
  -s-\frac{(3-2s)^{2}}{3(2-s)}\ge -1-3=-4 .
\]
Hence $p$ is nonincreasing in $[0,1]$, $0=p(1)\le p\le p(0)=1$, and $|p'|\le4$. In $(0,1)$ we
have $\tilde\zeta'=(1-s)t^{-s}>0$ and $\tilde\zeta''=-s(1-s)t^{-1-s}<0$, and in $(1,2)$ we have
$\tilde\zeta'=(1-s)p(t-1)\ge0$ and $\tilde\zeta''=(1-s)p'(t-1)\le0$. So $\tilde\zeta$ is
nondecreasing and concave, and $\tilde\zeta(2)\le1+(1-s)\le2$. Finally, for $1<t\le2$ we have
$t^{-s}\ge\frac12$ and $t^{-1-s}\ge\frac14$, while $\tilde\zeta'\le1$ and $|\tilde\zeta''|\le4$,
which gives \eqref{eq:rhobounds}.
\end{proof}

The next lemma contains the construction of the barriers for the lower estimate. We recall that
$\lambda$ is the ellipticity constant in \eqref{eq:H1}, and that $\kappa_\Om$, $M_\Om$, $\mu_\Om$
and $c_{\max}$ are fixed in Section~\ref{sec:nonlocal}.

\begin{lemma}[Barrier for the lower estimate]\label{lem:lowerbarrier}
Assume \eqref{eq:H1}--\eqref{eq:H3}, \eqref{eq:beta1}--\eqref{eq:beta3} and
\eqref{eq:phi3}. Let $\eta\in[0,1)$, let $f\in C(\Om)$ with $f\ge0$ satisfy \eqref{eq:Fminus}, let
$\tau\in(1-\eta,2]$ and put $c:=\sqrt{\tau\thmax}$. There are $\mu_1\in(0,\mu_\Om/32]$,
$\bar\mu\in(0,\mu_1]$, $\Theta_0>0$ and a function $\dd_*\colon(0,\bar\mu)\to(0,\infty)$ with
$\dd_*(\mu)\to0$ as $\mu\to0$, such that for every $\mu\in(0,\bar\mu)$ there is a function
$\Xi_\mu\colon\RN\to[0,\infty)$ with the following properties.
\begin{enumerate}[label=\textup{(\alph*)},leftmargin=2em]
\item $\Xi_\mu$ is continuous in $\Om$, $\Xi_\mu=0$ in $\RN\setminus\Gamma_{\mu_1}$ and
  $\Xi_\mu\le\ph(c\mu)$. In particular $\Xi_\mu\in\Lone$.
\item For every $x\in\Gamma_{\mu_1}$,
  \begin{equation}\label{eq:Xilower}
    \Xi_\mu(x)\ge \ph\bigl(c(\dd(x)+\mu)\bigr)-\ph(c\mu_1)-2\Theta_0\,\ph(c\mu)\,\dd_*(\mu)^{2-2s}.
  \end{equation}
\item If $x\in\Gamma_{\mu_1}$ and $\Xi_\mu(x)>0$, then $\Xi_\mu$ is of class $C^{2}$ in a
  neighbourhood of $x$ and $\Lc\Xi_\mu(x)\le f(x)$.
\end{enumerate}
\end{lemma}

\begin{proof}
We set
\[
  m':=\tfrac12\thmax(\tau-1+\eta)>0 ,
\]
and we fix $\eps_1>0$ so small that $(\thmax+\eps_1)(1-\eta+\eps_1)-\tau\thmax\le-m'$.

We first fix the constants. Let $C_{N,s}$ be the constant of Lemma~\ref{lem:upperfrac} and let
$C_{1/2}$ be the constant of the first inequality in \ref{P2} with $\kappa=1/2$. We put
\[
  C_3:=4C_{N,s},\qquad C_4:=2c_{\max}\kappa_\Om,\qquad
  C_5:=C_\zeta\bigl(M_\Om+32a^{*}C_3\bigr),\qquad \Theta_0:=\frac{2a^{*}C_3}{\lambda s(1-s)} .
\]
We choose $\mu_1\in(0,\mu_\Om/32]$ with the following properties. By \eqref{eq:thetaclose} and
\eqref{eq:Fminus},
\begin{equation}\label{eq:mu1choice}
  \frac{w(x)}{a(x)}\le\thmax+\eps_1\qquad\text{and}\qquad
  f(x)\ge(\eta-\eps_1)\,w(x)\,\beta\bigl(\ph(\sqrt{(1-\eta)\thmax}\,\dd(x))\bigr)
  \qquad\text{for }x\in\Gamma_{\mu_1}.
\end{equation}
By \eqref{eq:ratio0} and \ref{P3}, we may also require
\begin{equation}\label{eq:mu1small}
\begin{gathered}
  cM_\Om\frac{|\ph'(\sigma)|}{\ph''(\sigma)}\le\frac{\lambda m'}8\quad\text{for }0<\sigma<2c\mu_1,\\
  a^{*}C_3C_4\,\mu_1^{2-2s}\le\frac{\lambda m'}8,\qquad
  a^{*}C_3(2c)^{2s}\omega(2c\mu_1)\le\frac{\lambda m'}4 .
\end{gathered}
\end{equation}
For $\mu\in(0,\mu_1)$ we define
\begin{equation}\label{eq:dstar}
  \dd_*(\mu):=2c\mu\Bigl(\frac{4a^{*}C_3\,\omega(2c\mu)}{\lambda m'}\Bigr)^{\frac1{2s}},\qquad
  \zeta_\mu(t):=\dd_*^{1-s}\,\tilde\zeta\bigl(t/\dd_*\bigr),\qquad
  \Theta_\mu:=\Theta_0\,\ph(c\mu)\,\dd_*^{1-s},
\end{equation}
where $\dd_*=\dd_*(\mu)$. Since $\omega(2c\mu)\to0$ by \ref{P3}, we have $\dd_*(\mu)/\mu\to0$ as
$\mu\to0$, and in particular $\dd_*(\mu)\to0$. By Lemma~\ref{lem:corrector}, the function
$\zeta_\mu$ is nondecreasing, concave and of class $C^{2}$ in $(0,\infty)$, and
\begin{equation}\label{eq:rhomu}
\begin{gathered}
  \zeta_\mu(t)=t^{1-s}\ \ \text{for }0\le t\le\dd_*,\qquad
  \zeta_\mu'=\zeta_\mu''=0\ \ \text{in }[2\dd_*,\infty),\qquad
  0\le\zeta_\mu\le2\dd_*^{1-s},\\
  0\le\zeta_\mu'(t)\le C_\zeta\,t^{-s},\qquad |\zeta_\mu''(t)|\le C_\zeta\,t^{-1-s}\qquad\text{for }t>0 .
\end{gathered}
\end{equation}
Write $W:=\omega(2c\mu)$ and $K_*:=(4a^{*}C_3/(\lambda m'))^{1/(2s)}$, so that
$\dd_*=2c\mu\,K_*W^{1/(2s)}$. A direct computation gives
\begin{multline}\label{eq:Rmu}
  R(\mu):=C_5\Theta_0C_{1/2}\,(2c\mu)^{2s}\,W\bigl(\dd_*^{1-2s}+\dd_*^{2-4s}\bigr)\\
  =C_5\Theta_0C_{1/2}\Bigl(K_*^{1-2s}\,2c\mu\,W^{\frac1{2s}}+K_*^{2-4s}(2c\mu)^{2-2s}\,W^{\frac{1-s}{s}}\Bigr),
\end{multline}
and therefore $R(\mu)\to0$ as $\mu\to0$. Let $\dd_0\in(0,\mu_\Om)$ be such that
\begin{equation}\label{eq:delta0}
  M_\Om C_\zeta\,t+8a^{*}C_3C_\zeta\,t^{2-2s}\le\tfrac12\lambda s(1-s)\qquad\text{for }0<t<\dd_0 .
\end{equation}
We fix $\bar\mu\in(0,\mu_1]$ such that, for every $\mu\in(0,\bar\mu)$,
\begin{equation}\label{eq:mubar}
  \dd_*(\mu)\le\frac\mu4,\qquad \dd_*(\mu)\le\dd_0,\qquad R(\mu)\le\frac{\lambda m'}4 .
\end{equation}

We now define the barrier and prove (a) and (b). For $\mu\in(0,\bar\mu)$ we define
\begin{equation}\label{eq:Ximu}
\begin{gathered}
  F_\mu:=\ph\bigl(c(\dd+\mu)\bigr)-\ph\bigl(c(\mu_1+\mu)\bigr)-\Theta_\mu\,\zeta_\mu(\dd),\\
  \Xi_\mu:=F_\mu^{+}\ \ \text{in }\Gamma_{2\mu_1},\qquad \Xi_\mu:=0\ \ \text{in }\RN\setminus\Gamma_{2\mu_1}.
\end{gathered}
\end{equation}
The function $F_\mu$ is of class $C^{2}$ in $\Gamma_{2\mu_1}$, and $F_\mu\le0$ where
$\dd\ge\mu_1$. Hence $\Xi_\mu$ is continuous in $\Om$, $\Xi_\mu=0$ in $\RN\setminus\Gamma_{\mu_1}$,
and $0\le\Xi_\mu\le\ph(c\mu)$. This proves (a). In $\Gamma_{\mu_1}$ we have $\Xi_\mu\ge F_\mu$,
$\ph(c(\mu_1+\mu))\le\ph(c\mu_1)$ and, by \eqref{eq:dstar} and \eqref{eq:rhomu},
$\Theta_\mu\zeta_\mu(\dd)\le2\Theta_0\,\ph(c\mu)\,\dd_*^{2-2s}$. This proves (b).

Finally we prove (c). Let $\mu\in(0,\bar\mu)$ and let $x\in\Gamma_{\mu_1}$
with $\Xi_\mu(x)>0$. Then $\Xi_\mu=F_\mu$ near $x$, so $\Xi_\mu$ is of class $C^{2}$ near $x$. Put
$d:=\dd(x)$, $\varsigma:=c(d+\mu)$ and $B:=B_{d/2}(x)$. Every $y\in B$ satisfies
$d/2<\dd(y)<3d/2<2\mu_1$, so $B\subset\Gamma_{2\mu_1}$, and in $B$ we have $\Xi_\mu\ge F_\mu$, with
equality at $x$. Moreover $\varsigma<2c\mu_1<\xi_*$. By \eqref{eq:convex}, the function
$\ph(c(\dd+\mu))$ satisfies \eqref{eq:semiconvex} in $B$ with the constant
$C_4\,\ph''(\varsigma)$. By \eqref{eq:localprofile}, \eqref{eq:rhomu} and $2\kappa_\Om\dd(y)\le1$, we have in $B$
\[
  \bigl|D^{2}\zeta_\mu(\dd)\bigr|\le|\zeta_\mu''(\dd)|+2\kappa_\Om\zeta_\mu'(\dd)\le2C_\zeta\,\dd^{-1-s}\le8C_\zeta\,d^{-1-s},
\]
and $D^{2}\zeta_\mu(\dd)=0$ in $B$ if $d\ge4\dd_*$. Hence $F_\mu$ satisfies
\eqref{eq:semiconvex} with
$K=C_4\ph''(\varsigma)+\Theta_\mu\sup_{B}|D^{2}\zeta_\mu(\dd)|$, and Lemma~\ref{lem:upperfrac} with $r=d/2$ and
$\Xi_\mu(x)\le\ph(\varsigma)$ gives
\begin{equation}\label{eq:fracXi}
  (-\Delta)^s\Xi_\mu(x)\le C_3\Bigl(d^{2-2s}\bigl(C_4\ph''(\varsigma)+\Theta_\mu\sup_{B}|D^{2}\zeta_\mu(\dd)|\bigr)+d^{-2s}\ph(\varsigma)\Bigr).
\end{equation}
The local part is computed with \eqref{eq:localprofile}. Since $\zeta_\mu''\le0$ and $a\ge\lambda$,
\[
  -\operatorname{div}(A\nabla F_\mu)(x)\le-c^{2}a\,\ph''(\varsigma)+cM_\Om|\ph'(\varsigma)|
  +\Theta_\mu\bigl(\lambda\zeta_\mu''(d)+M_\Om\zeta_\mu'(d)\bigr).
\]
Since $0<\Xi_\mu(x)\le\ph(\varsigma)$, we have $\beta(\Xi_\mu(x))\le\ph''(\varsigma)$. Since
$\varsigma>cd>\sqrt{(1-\eta)\thmax}\,d$ and $\ph''$ is nonincreasing,
\[
  \ph''(\varsigma)\le\beta\bigl(\ph(\sqrt{(1-\eta)\thmax}\,d)\bigr),
\]
so \eqref{eq:mu1choice} and $f\ge0$ give $f(x)\ge(\eta-\eps_1)w(x)\ph''(\varsigma)$. Moreover
\[
  -c^{2}a+w-(\eta-\eps_1)w=a\Bigl(\frac wa(1-\eta+\eps_1)-\tau\thmax\Bigr)\le-a\,m'\le-\lambda m'
\]
by \eqref{eq:mu1choice} and the choice of $\eps_1$. Collecting these estimates and using
$a_s\le a^{*}$, we obtain
\begin{multline}\label{eq:LXi}
  \Lc\Xi_\mu(x)-f(x)\le\ph''(\varsigma)\Bigl[-\lambda m'+cM_\Om\frac{|\ph'(\varsigma)|}{\ph''(\varsigma)}
  +a^{*}C_3C_4\,d^{2-2s}\Bigr]+a^{*}C_3\,d^{-2s}\ph(\varsigma)\\
  +\Theta_\mu\Bigl(\lambda\zeta_\mu''(d)+M_\Om\zeta_\mu'(d)+a^{*}C_3\,d^{2-2s}\sup_{B}|D^{2}\zeta_\mu(\dd)|\Bigr).
\end{multline}
By \eqref{eq:mu1small}, the bracket in the first line is at most $-\frac34\lambda m'$. We call
$J:=a^{*}C_3d^{-2s}\ph(\varsigma)$ the jump term and $Q$ the second line of \eqref{eq:LXi}.

Assume first $d\ge\dd_*$. Then
\[
  J=a^{*}C_3\Bigl(\frac{\varsigma}{d}\Bigr)^{2s}\frac{\ph(\varsigma)}{\varsigma^{2s}\ph''(\varsigma)}\,\ph''(\varsigma)
  \le a^{*}C_3\Bigl(\frac{\varsigma}{d}\Bigr)^{2s}\omega(\varsigma)\,\ph''(\varsigma).
\]
If $d\ge\mu$, then $\varsigma\le2cd$ and $\varsigma<2c\mu_1$, so $J\le\frac14\lambda m'\ph''(\varsigma)$
by \eqref{eq:mu1small}. If $\dd_*\le d<\mu$, then $\varsigma<2c\mu$ and
\[
  J\le a^{*}C_3\Bigl(\frac{2c\mu}{\dd_*}\Bigr)^{2s}\omega(2c\mu)\,\ph''(\varsigma)=\frac{\lambda m'}4\,\ph''(\varsigma)
\]
by the definition \eqref{eq:dstar} of $\dd_*$. We estimate $Q$ in two cases.

\emph{Case $d\ge4\dd_*$.} Then $\zeta_\mu'(d)=\zeta_\mu''(d)=0$ and $D^{2}\zeta_\mu(\dd)=0$ in $B$, so
$Q=0$.

\emph{Case $\dd_*\le d<4\dd_*$.} Since $\zeta_\mu''\le0$, by \eqref{eq:rhomu} and the bound on
$D^{2}\zeta_\mu(\dd)$,
\[
  Q\le\Theta_\mu\bigl(M_\Om C_\zeta\,d^{-s}+8a^{*}C_3C_\zeta\,d^{1-3s}\bigr)
  \le C_5\,\Theta_\mu\bigl(\dd_*^{-s}+\dd_*^{1-3s}\bigr)
  =C_5\Theta_0\,\ph(c\mu)\bigl(\dd_*^{1-2s}+\dd_*^{2-4s}\bigr),
\]
where we used $d^{-s}\le\dd_*^{-s}$ and $d^{1-3s}\le4\dd_*^{1-3s}$, which holds for both signs of
$1-3s$. Since $d+\mu<4\dd_*+\mu\le2\mu$ by \eqref{eq:mubar}, we have $\varsigma<2c\mu$ and
$\ph''(\varsigma)\ge\ph''(2c\mu)$. By \ref{P2} and \ref{P3},
\[
  \ph(c\mu)\le C_{1/2}\,\ph(2c\mu)\le C_{1/2}\,(2c\mu)^{2s}\,\omega(2c\mu)\,\ph''(2c\mu) .
\]
Therefore $Q\le R(\mu)\,\ph''(\varsigma)\le\frac14\lambda m'\ph''(\varsigma)$ by \eqref{eq:Rmu}
and \eqref{eq:mubar}.

In both cases \eqref{eq:LXi} gives $\Lc\Xi_\mu(x)-f(x)\le-\frac14\lambda m'\ph''(\varsigma)<0$.

\emph{Case $d<\dd_*$.} Here the jump term is absorbed by the corrector. By \eqref{eq:rhomu},
$\zeta_\mu''(d)=-s(1-s)d^{-1-s}$ and $\zeta_\mu'(d)=(1-s)d^{-s}\le C_\zeta d^{-s}$. Since
$d<\dd_*\le\dd_0$, \eqref{eq:delta0} gives
\[
  Q\le\Theta_\mu\,d^{-1-s}\Bigl(-\lambda s(1-s)+M_\Om C_\zeta\,d+8a^{*}C_3C_\zeta\,d^{2-2s}\Bigr)
  \le-\tfrac12\lambda s(1-s)\,\Theta_\mu\,d^{-1-s}.
\]
By \eqref{eq:dstar} and $d<\dd_*$,
\[
  \Theta_\mu\,d^{-1-s}=\Theta_0\,\ph(c\mu)\,d^{-2s}\Bigl(\frac{\dd_*}{d}\Bigr)^{1-s}\ge\Theta_0\,\ph(c\mu)\,d^{-2s}.
\]
Since $\varsigma>c\mu$, we have $\ph(\varsigma)\le\ph(c\mu)$, and the choice of $\Theta_0$ gives
\[
  J+Q\le d^{-2s}\ph(c\mu)\Bigl(a^{*}C_3-\tfrac12\lambda s(1-s)\Theta_0\Bigr)=0 .
\]
Hence \eqref{eq:LXi} gives $\Lc\Xi_\mu(x)-f(x)\le-\frac34\lambda m'\ph''(\varsigma)<0$. In all cases
$\Lc\Xi_\mu(x)\le f(x)$, which proves (c).
\end{proof}

\begin{proof}[Proof of Theorem~\ref{thm:twosided}\textup{(ii)}]
Since $v$ is continuous in $\Om$ and $v\ge0$ a.e.\ in $\RN$, we have $v\ge0$ in $\Om$. Fix
$\tau\in(1-\eta,2]$, put $c:=\sqrt{\tau\thmax}$, and let $\mu_1$, $\bar\mu$, $\Theta_0$, $\dd_*$
and $\Xi_\mu$ be given by Lemma~\ref{lem:lowerbarrier}.

We first compare $\Xi_\mu$ with $v$. Let $\mu\in(0,\bar\mu)$. We apply Lemma~\ref{lem:comp} in
$D=\Gamma_{\mu_1}$ to $\Xi_\mu$ and $v$, with $F=f$. Both functions belong to $\Lone$ and are
continuous and nonnegative in $D$. Outside $D$ we have $\Xi_\mu=0\le v$ a.e. As $x\to\pOm$,
$\Xi_\mu$ stays bounded while $v\to+\infty$, and at points $x_0$ with $\dd(x_0)=\mu_1$ we have
$\Xi_\mu(x_0)=0\le v(x_0)$ and both functions are continuous. If $\Xi_\mu(x)>v(x)$, then
$\Xi_\mu(x)>0$, and by Lemma~\ref{lem:lowerbarrier}(c) the function $\Xi_\mu$ is of class $C^{2}$
near $x$ with $\Lc\Xi_\mu(x)\le f(x)\le\Lc v(x)$. Hence $\Xi_\mu\le v$ in $\Gamma_{\mu_1}$, and
\eqref{eq:Xilower} gives
\begin{equation}\label{eq:lowerbound-mu}
  v(x)\ge \ph\bigl(c(\dd(x)+\mu)\bigr)-\ph(c\mu_1)-2\Theta_0\,\ph(c\mu)\,\dd_*(\mu)^{2-2s}
  \qquad\text{for }x\in\Gamma_{\mu_1},\ \mu\in(0,\bar\mu).
\end{equation}

To conclude, we choose $\mu$ proportional to $\dd(x)$. Fix $\theta\in(0,1)$. For $x\in\Gamma_{\bar\mu}$ we choose
$\mu=\theta\dd(x)$ in \eqref{eq:lowerbound-mu}. By \ref{P2} with $\kappa=\theta/(1+\theta)$,
\[
  \ph\bigl(c\theta\dd(x)\bigr)\le C_\kappa\,\ph\bigl(c(1+\theta)\dd(x)\bigr),
\]
and therefore
\[
  \frac{v(x)}{\ph\bigl(c(1+\theta)\dd(x)\bigr)}\ge 1-\frac{\ph(c\mu_1)}{\ph\bigl(c(1+\theta)\dd(x)\bigr)}
  -2\Theta_0C_\kappa\,\dd_*\bigl(\theta\dd(x)\bigr)^{2-2s}.
\]
The last two terms tend to $0$ as $\dd(x)\to0$. Thus, for every $\tau\in(1-\eta,2]$ and every
$\theta\in(0,1)$, with $c=\sqrt{\tau\thmax}$,
\begin{equation}\label{eq:liminf-theta}
  \liminf_{\dd(x)\to0}\frac{v(x)}{\ph\bigl(c(1+\theta)\dd(x)\bigr)}\ge1 .
\end{equation}
Let $k>1$ and let $\theta_k$ be given by Lemma~\ref{lem:BM}. We choose $\tau>1-\eta$
and $\theta>0$ so close to $1-\eta$ and $0$, respectively, that
\[
  \theta':=1-\frac{1}{1+\theta}\sqrt{\frac{1-\eta}{\tau}}\ \in(0,\theta_k] .
\]
Then $\sqrt{(1-\eta)\thmax}\,\dd=(1-\theta')\,c(1+\theta)\dd$, and \eqref{eq:BM} gives
\[
  \ph\bigl(\sqrt{(1-\eta)\thmax}\,\dd\bigr)\le k\,\ph\bigl(c(1+\theta)\dd\bigr)\qquad\text{for small }\dd .
\]
Together with \eqref{eq:liminf-theta}, the lower limit in \eqref{eq:lower-concl} is at least
$1/k$. Since $k>1$ is arbitrary, \eqref{eq:lower-concl} follows.

Finally, under the standing assumptions a large solution $u$ is a classical solution with $u\ge0$
in $\RN$, so it satisfies \eqref{eq:lower-concl} when $f\ge0$ satisfies \eqref{eq:Fminus}. An
element of $\Acl$ satisfies in addition the a priori bound required in (i).
\end{proof}

\subsection{Nonexistence}
The lower estimate and the integrability of large solutions give Theorem~\ref{thm:existence}(b).

\begin{proof}[Proof of Theorem~\ref{thm:existence}\textup{(b)}]
Let $v\in\Lone\cap C^{2}(\Om)$ with $v\ge0$ a.e.\ in $\RN$, $\Lc v\ge0$ in $\Om$ and
$v(x)\to+\infty$ as $\dd(x)\to0$. The source $f\equiv0$ satisfies \eqref{eq:Fminus} with
$\eta=0$, so Theorem~\ref{thm:twosided}(ii) gives $\mu_3\in(0,\mu_\Om)$ such that
\[
  v(x)\ge \tfrac12\,\ph\bigl(\sqrt{\thmax}\,\dd(x)\bigr)\qquad\text{for }x\in\Gamma_{\mu_3}.
\]
Since $v\in\Lone$ and $\Om$ is bounded, $v\in L^{1}(\Om)$. By the coarea formula and
Lemma~\ref{lem:distance}(c),
\[
  \infty>\int_{\Gamma_{\mu_3}}v\,dy\ge \frac12\int_0^{\mu_3}\ph\bigl(\sqrt{\thmax}\,t\bigr)\,\Hm(S_t)\,dt
  \ge \frac{\Hm(\pOm)}{2^{N}\sqrt{\thmax}}\int_0^{\sqrt{\thmax}\,\mu_3}\ph(\tau)\,d\tau .
\]
Hence $\ph$ is integrable near the origin, which contradicts the assumption. If $f\in C(\Om)$ with
$f\ge0$ and $u$ is a large solution, then $u\ge0$ in $\Om$ by Definition~\ref{def:solution},
$u=g\ge0$ a.e.\ in $\RN\setminus\Om$ by \eqref{eq:H4}, and $\Lc u=f\ge0$ in $\Om$. Thus $u$ is a
function as above, and no large solution exists.
\end{proof}

\section{Exact behaviour, uniqueness and regularly varying nonlinearities}\label{sec:uniqueness}

We first show that two large solutions with the same first-order behaviour coincide. Together with
the estimates of Section~\ref{sec:asymptotics}, this gives Theorems~\ref{thm:exact} and~\ref{thm:slow}.

\begin{lemma}\label{lem:uniq}
Assume \eqref{eq:H1}--\eqref{eq:H4}, \eqref{eq:beta1} and \eqref{eq:beta4}, and let $f\ge0$. If $u$ and
$v$ are large solutions with
\begin{equation}\label{eq:uvratio}
  \lim_{\dd(x)\to0}\frac{u(x)}{v(x)}=1 ,
\end{equation}
then $u=v$.
\end{lemma}

\begin{proof}
Fix $\eps>0$. By \eqref{eq:beta4}, $\beta((1+\eps)t)\ge(1+\eps)\beta(t)$ for $t\ge0$. Since $w>0$ and
$f\ge0$,
\[
  \Lc\bigl((1+\eps)v\bigr)\ge (1+\eps)\,\Lc v=(1+\eps)f\ge f=\Lc u\qquad\text{in }\Om .
\]
Outside $\Om$ we have $u=g\le(1+\eps)g$, because $g\ge0$. By \eqref{eq:uvratio} and \eqref{eq:bc},
$u-(1+\eps)v=v(u/v-1-\eps)\to-\infty$ as $\dd(x)\to0$. Lemma~\ref{lem:comp} with $D=\Om$ gives
$u\le(1+\eps)v$ in $\Om$. Letting $\eps\to0$ and exchanging $u$ and $v$ we obtain $u=v$.
\end{proof}

\begin{proof}[Proof of Theorem~\ref{thm:exact}]
Since $\vartheta\equiv\vartheta_0$ on $\pOm$, we have $\thmin=\thmax=\vartheta_0$, and
\eqref{eq:exact-hyp} implies \eqref{eq:Fplus} and \eqref{eq:Fminus}. By
Theorem~\ref{thm:existence}(a), $\Acl\neq\emptyset$, and by Theorem~\ref{thm:twosided} every
$u\in\Acl$ satisfies \eqref{eq:exact-concl}. If $\beta$ satisfies \eqref{eq:beta4} and $u,v\in\Acl$,
then both are asymptotic to $\ph(\sqrt{(1-\eta)\vartheta_0}\,\dd)$, so \eqref{eq:uvratio} holds and
Lemma~\ref{lem:uniq} gives $u=v$.
\end{proof}

\begin{proof}[Proof of Theorem~\ref{thm:slow}]
Since $w\ge w_*>0$, condition \eqref{eq:slow-hyp} implies \eqref{eq:Fplus} with $\eta=0$, and
\eqref{eq:Fminus} with $\eta=0$ holds because $f\ge0$. By Theorem~\ref{thm:existence}(a),
$\Acl\neq\emptyset$. Let $u\in\Acl$. Theorem~\ref{thm:twosided} gives
\[
  \limsup_{\dd(x)\to0}\frac{u(x)}{\ph(\sqrt{\thmin}\,\dd(x))}\le1
  \qquad\text{and}\qquad
  \liminf_{\dd(x)\to0}\frac{u(x)}{\ph(\sqrt{\thmax}\,\dd(x))}\ge1 .
\]
By \eqref{eq:slow}, both $\ph(\sqrt{\thmin}\,\dd)$ and $\ph(\sqrt{\thmax}\,\dd)$ are asymptotic to
$\ph(\dd)$, which proves \eqref{eq:slow-concl}. Uniqueness under \eqref{eq:beta4} follows from
\eqref{eq:slow-concl} and Lemma~\ref{lem:uniq}.
\end{proof}

\subsection{Regularly varying nonlinearities}
Karamata's theory of regular variation is a standard tool in the study of the boundary behaviour
of large solutions of local problems, see for instance \cite{CirsteaRadulescu}. A positive
measurable function $h$ defined near the origin is \emph{regularly varying at the
origin} with index $\iota\in\mathbb{R}$ if $h(\kappa\xi)/h(\xi)\to\kappa^{\iota}$ as
$\xi\to0^{+}$ for every $\kappa>0$, that is, if $x\mapsto h(1/x)$ is regularly varying at
infinity with index $-\iota$. We use the following standard facts, see
\cite[Sections~1.2--1.5]{BGT}. Let $h$ be regularly varying at infinity with index $\iota$.
\begin{enumerate}[label=\textup{(R\arabic*)},leftmargin=2.6em]
\item\label{R1} The limit $h(\kappa t)/h(t)\to\kappa^{\iota}$ is uniform for $\kappa$ in
  compact subsets of $(0,\infty)$.
\item\label{R2} $\log h(t)/\log t\to\iota$ as $t\to\infty$. In particular $h(t)\to0$ if $\iota<0$.
\item\label{R3} Assume that $h$ is locally bounded. If $\iota>-1$, then
  $\int_{A}^{t}h\sim t\,h(t)/(\iota+1)$. If $\iota<-1$, then $\int^{\infty}h<\infty$ and
  $\int_t^{\infty}h\sim t\,h(t)/(-\iota-1)$. If $\iota=-1$ and $\int^{\infty}h<\infty$, then
  $t\mapsto\int_t^{\infty}h$ is slowly varying.
\end{enumerate}
Here $F\sim G$ means $F/G\to1$. Products and quotients of regularly varying functions are
regularly varying, with the sum and the difference of the indices, and a function asymptotic
to a regularly varying function is regularly varying with the same index.

\begin{proposition}\label{prop:RV}
Let $s\in(0,1)$ and let $\beta$ satisfy \eqref{eq:beta1} and \eqref{eq:RVdef} with $q>1$, and put
$\gamma_q:=2/(q-1)$. Then the following properties hold.
\begin{enumerate}[label=\textup{(\roman*)},leftmargin=2.2em]
\item $\beta$ satisfies \eqref{eq:beta2} and \eqref{eq:beta3}, the profile $\ph$ is regularly
  varying at the origin with index $-\gamma_q$, and $\beta\circ\ph$ is regularly varying at the
  origin with index $-\gamma_q-2$.
\item $\beta$ satisfies \eqref{eq:phi2} and \eqref{eq:phi3}.
\item \eqref{eq:phi1} holds if and only if \eqref{eq:KOint} holds. Writing
  $\beta(t)=t^{q}\ell(t)$, condition \eqref{eq:KOint} holds if $q>3$, fails if $q<3$, and for
  $q=3$ it is equivalent to \eqref{eq:critical}.
\end{enumerate}
\end{proposition}

\begin{proof}
We first study the function $\psi$. By \ref{R3} with $\iota=q$,
\[
  B(t)=B(1)+\int_1^{t}\beta(\tau)\,d\tau\sim\frac{t\,\beta(t)}{q+1}\qquad\text{as }t\to\infty,
\]
so $B$ is regularly varying at infinity with index $q+1$, and $(2B)^{-1/2}$ with index
$-(q+1)/2<-1$. By \ref{R3}, the integral in \eqref{eq:beta2} is finite and
\begin{equation}\label{eq:psiRV}
  \psi(t)\sim\frac{2}{q-1}\,\frac{t}{\sqrt{2B(t)}}\qquad\text{as }t\to\infty .
\end{equation}
Hence $\psi$ is regularly varying at infinity with index $-1/\gamma_q$, and
$\psi(\varrho t)/\psi(t)\to\varrho^{-1/\gamma_q}>1$ for $\varrho\in(0,1)$, which is \eqref{eq:beta3}.

Next we show that the profile is regularly varying at the origin. Let $\kappa>0$, $m:=\kappa^{-\gamma_q}$ and $\eps\in(0,1)$. As
$\xi\to0^{+}$ we have $t:=\ph(\xi)\to\infty$ and
\[
  \frac{\psi\bigl(m(1+\eps)t\bigr)}{\psi(t)}\longrightarrow\kappa\,(1+\eps)^{-1/\gamma_q}<\kappa,
  \qquad
  \frac{\psi\bigl(m(1-\eps)t\bigr)}{\psi(t)}\longrightarrow\kappa\,(1-\eps)^{-1/\gamma_q}>\kappa .
\]
Since $\psi(t)=\xi$, for $\xi$ small we obtain
$\psi(m(1+\eps)t)<\psi(\ph(\kappa\xi))<\psi(m(1-\eps)t)$, and since $\psi$ is decreasing,
$m(1-\eps)\ph(\xi)<\ph(\kappa\xi)<m(1+\eps)\ph(\xi)$. As $\eps$ is arbitrary,
$\ph(\kappa\xi)/\ph(\xi)\to\kappa^{-\gamma_q}$. Next, \ref{R1} applied to $\beta$ gives
\[
  \frac{\beta(\ph(\kappa\xi))}{\beta(\ph(\xi))}
  =\frac{\beta\bigl(m(\xi)\,\ph(\xi)\bigr)}{\beta(\ph(\xi))}\longrightarrow m^{q}=\kappa^{-\gamma_q q}
  =\kappa^{-\gamma_q-2},\qquad m(\xi):=\frac{\ph(\kappa\xi)}{\ph(\xi)}\to m ,
\]
because $\gamma_q q=\gamma_q+2$. This proves (i).

We now prove (ii). By (i), $\beta(\ph(\xi/2))/\beta(\ph(\xi))\to2^{\gamma_q+2}$, so
\eqref{eq:phi2} holds with $C_0:=2^{\gamma_q+2}+1$ and some $\xi_0>0$. The function
$\ph(\xi)/(\xi^{2s}\beta(\ph(\xi)))$ is regularly varying at the origin with index
$-\gamma_q-2s+\gamma_q+2=2-2s>0$, so it tends to $0$ by \ref{R2}. This is \eqref{eq:phi3}.

Finally we prove (iii). By \eqref{eq:intprofile}, \eqref{eq:phi1} implies \eqref{eq:KOint}.
Conversely, assume \eqref{eq:KOint}, so that $\Ip(\xi)<\infty$. By \ref{R2},
$\log\ph(\xi)/\log\xi\to-\gamma_q$, so $\ph(\xi)\ge\xi^{-(1+\gamma_q)/2}$ for small $\xi$ if $\gamma_q>1$.
Hence $\gamma_q\le1$. We claim that $\Ip$ is regularly varying at the origin with index $1-\gamma_q$.
Indeed,
\[
  \Ip(1/x)=\int_x^{\infty}\ph(1/r)\,r^{-2}\,dr ,
\]
and $r\mapsto\ph(1/r)r^{-2}$ is regularly varying at infinity with index $\gamma_q-2$. If
$\gamma_q<1$, \ref{R3} gives $\Ip(\xi)\sim\xi\ph(\xi)/(1-\gamma_q)$. If $\gamma_q=1$, \ref{R3} shows
that $x\mapsto\Ip(1/x)$ is slowly varying. In both cases the claim holds, and then
$\Ip(\xi)/(\xi^{1+2s}\beta(\ph(\xi)))$ is regularly varying at the origin with index
$(1-\gamma_q)-(1+2s)+(\gamma_q+2)=2-2s>0$. By \ref{R2} it tends to $0$, which is \eqref{eq:phi1}.

Since $B$ is regularly varying at infinity with index $q+1$, the function $r\,B(r)^{-1/2}$ is
regularly varying at infinity with index
$(1-q)/2$, which is smaller than $-1$ if $q>3$ and larger than $-1$ if $q<3$. In the first case
\eqref{eq:KOint} holds by \ref{R3}, and in the second one it fails by \ref{R2}. If $q=3$, then
$B(r)\sim r^{4}\ell(r)/4$ and $r\,B(r)^{-1/2}\sim2/(r\sqrt{\ell(r)})$, so \eqref{eq:KOint} is
equivalent to \eqref{eq:critical}.
\end{proof}

\begin{proof}[Proof of Corollary~\ref{cor:qthree}]
By Proposition~\ref{prop:RV}, $\beta$ satisfies \eqref{eq:beta1}--\eqref{eq:beta3},
\eqref{eq:phi2} and \eqref{eq:phi3}. Assume \eqref{eq:KOint}. Then \eqref{eq:phi1} holds by
Proposition~\ref{prop:RV}(iii). Since $f$ is bounded and $\beta(\ph(\xi))\to+\infty$ as
$\xi\to0^{+}$, condition \eqref{eq:Fplus} holds with $\eta=0$, and
Theorem~\ref{thm:existence}(a) gives a large solution. If \eqref{eq:KOint} fails, then $\ph$ is
not integrable at the origin by \eqref{eq:intprofile}, and Theorem~\ref{thm:existence}(b) shows
that there is no large solution. The last assertion is Proposition~\ref{prop:RV}(iii).
\end{proof}

For regularly varying nonlinearities, Theorems~\ref{thm:twosided} and~\ref{thm:exact} give the
first-order behaviour in terms of $\ph(\dd)$, with constants depending only on $\vartheta$ and
$q$.

\begin{corollary}\label{cor:RVrate}
Assume \eqref{eq:H1}--\eqref{eq:H4}, let $\beta$ satisfy \eqref{eq:beta1}, \eqref{eq:RVdef}
with $q>1$ and \eqref{eq:KOint}, and let $f\in C^{0,\alpha}_{\mathrm{loc}}(\Om)$ with $f\ge0$
satisfy
\begin{equation}\label{eq:RV-source}
  \lim_{\dd(x)\to0}\frac{f(x)}{\beta\bigl(\ph(\dd(x))\bigr)}=0 .
\end{equation}
Then $\Acl\neq\emptyset$ and every $u\in\Acl$ satisfies
\begin{equation}\label{eq:RV-bounds}
  (\thmax)^{-\frac{1}{q-1}}\le\liminf_{\dd(x)\to0}\frac{u(x)}{\ph(\dd(x))}
  \le\limsup_{\dd(x)\to0}\frac{u(x)}{\ph(\dd(x))}\le(\thmin)^{-\frac{1}{q-1}} .
\end{equation}
If $\vartheta\equiv\vartheta_0$ on $\pOm$, then $u(x)/\ph(\dd(x))\to\vartheta_0^{-1/(q-1)}$ as
$\dd(x)\to0$ for every $u\in\Acl$, and if in addition $\beta$ satisfies \eqref{eq:beta4}, then
$\Acl$ has exactly one element.
\end{corollary}

\begin{proof}
By Proposition~\ref{prop:RV} the standing assumptions hold. Let $\kappa>0$. By Proposition~\ref{prop:RV}(i),
\begin{equation}\label{eq:RVscale}
  \frac{\ph(\kappa\xi)}{\ph(\xi)}\to\kappa^{-\gamma_q}\qquad\text{and}\qquad
  \frac{\beta(\ph(\kappa\xi))}{\beta(\ph(\xi))}\to\kappa^{-\gamma_q-2}\qquad\text{as }\xi\to0^{+} .
\end{equation}
Since $w\ge w_*$, \eqref{eq:RV-source} and \eqref{eq:RVscale} with $\kappa=\sqrt{\thmin}$ give
\eqref{eq:Fplus} with $\eta=0$, and \eqref{eq:Fminus} with $\eta=0$ holds because $f\ge0$. By
Theorem~\ref{thm:existence}(a), $\Acl\neq\emptyset$. Let $u\in\Acl$. By
Theorem~\ref{thm:twosided} and \eqref{eq:RVscale} with $\kappa=\sqrt{\thmin}$ and
$\kappa=\sqrt{\thmax}$,
\[
  \limsup_{\dd(x)\to0}\frac{u(x)}{\ph(\dd(x))}
  =\limsup_{\dd(x)\to0}\frac{u(x)}{\ph(\sqrt{\thmin}\,\dd(x))}\,
  \frac{\ph(\sqrt{\thmin}\,\dd(x))}{\ph(\dd(x))}\le(\thmin)^{-\gamma_q/2},
\]
and in the same way the lower limit is at least $(\thmax)^{-\gamma_q/2}$. Since $\gamma_q/2=1/(q-1)$,
this is \eqref{eq:RV-bounds}. If $\vartheta\equiv\vartheta_0$, then \eqref{eq:RV-source} and
\eqref{eq:RVscale} give \eqref{eq:exact-hyp} with $\eta=0$, and Theorem~\ref{thm:exact} gives the
limit and the uniqueness.
\end{proof}

\subsection{Model nonlinearities}
We now verify the hypotheses for the model nonlinearities. For $\beta(t)=t^{q}$ with $q>1$ we
have $B(t)=t^{q+1}/(q+1)$, $t_\beta=0$, $\xi_1=\infty$, and \eqref{eq:defB} gives
\begin{equation}\label{eq:profile-power}
  \ph(\xi)=\Bigl(\frac{2(q+1)}{(q-1)^{2}}\Bigr)^{\frac{1}{q-1}}\xi^{-\frac{2}{q-1}} .
\end{equation}
For $\beta(t)=e^{t}-1$ we have $B(t)=e^{t}-1-t$, $t_\beta=0$ and $\xi_1=\infty$. Since
$e^{\tau}-1-\tau=e^{\tau}(1+o(1))$ as $\tau\to\infty$, we get
\[
  \psi(t)=\sqrt2\,e^{-t/2}\bigl(1+o(1)\bigr)\qquad\text{as }t\to\infty,
\]
and the identity $\psi(\ph(\xi))=\xi$ gives
\begin{equation}\label{eq:profile-exp}
  \ph(\xi)=\log\frac{2}{\xi^{2}}+o(1)\qquad\text{and}\qquad
  e^{\ph(\xi)}=\frac{2}{\xi^{2}}\bigl(1+o(1)\bigr)\qquad\text{as }\xi\to0^{+} .
\end{equation}

\begin{lemma}\label{lem:models}
Let $s\in(0,1)$. The function $\beta(t)=t^{q}$ satisfies \eqref{eq:beta1}--\eqref{eq:beta4},
\eqref{eq:phi2} and \eqref{eq:phi3} for every $q>1$. Its profile is integrable at the origin if
and only if $q>3$, and in that case \eqref{eq:phi1} holds. It does not satisfy \eqref{eq:slow}.
The function $\beta(t)=e^{t}-1$ satisfies \eqref{eq:beta1}--\eqref{eq:beta4},
\eqref{eq:phi1}--\eqref{eq:phi3} and \eqref{eq:slow}.
\end{lemma}

\begin{proof}
Both functions are locally Lipschitz, nondecreasing, convex and vanish at the origin, so
\eqref{eq:beta1} and \eqref{eq:beta4} hold, and \eqref{eq:beta2} is elementary. The quotient
$\beta(t)/t^{q'}$ is nondecreasing for large $t$ with $q'=q$ in the first case and any $q'>1$ in
the second one, so \eqref{eq:beta3} holds by Lemma~\ref{lem:growth}.

Let $\beta(t)=t^{q}$ and $\gamma_q:=2/(q-1)$. By \eqref{eq:profile-power} and the identity
$\gamma_q q=\gamma_q+2$,
\[
  \ph(\xi)=k_q\,\xi^{-\gamma_q},\qquad \beta\bigl(\ph(\xi)\bigr)=k_q^{q}\,\xi^{-\gamma_q-2},
\]
with $k_q>0$. Hence $\beta(\ph(\xi/2))=2^{\gamma_q+2}\beta(\ph(\xi))$, which is \eqref{eq:phi2}, and
\[
  \frac{\ph(\xi)}{\xi^{2s}\beta(\ph(\xi))}=k_q^{1-q}\,\xi^{2-2s}\longrightarrow0 ,
\]
which is \eqref{eq:phi3}. The profile is integrable at the origin if and only if $\gamma_q<1$, that
is $q>3$, and in that case $\Ip(\xi)=\xi\ph(\xi)/(1-\gamma_q)$, so \eqref{eq:phi1} follows from
\eqref{eq:phi3}. Since
$\ph(\kappa\xi)/\ph(\xi)=\kappa^{-\gamma_q}$, condition \eqref{eq:slow} fails.

Let $\beta(t)=e^{t}-1$. By \eqref{eq:profile-exp} the quotient
$\beta(\ph(\xi/2))/\beta(\ph(\xi))$ tends to $4$, so
\eqref{eq:phi2} holds with $C_0=5$ for small $\xi$, and
\[
  \frac{\ph(\xi)}{\xi^{2s}\beta(\ph(\xi))}=\frac{\xi^{2-2s}}{2}\Bigl(\log\frac{2}{\xi^{2}}+o(1)\Bigr)\bigl(1+o(1)\bigr)\longrightarrow0 ,
\]
which is \eqref{eq:phi3}. For \eqref{eq:phi1}, let $\xi_2\in(0,e^{-4})$ be such that
$|\ph(\tau)-\log(2/\tau^{2})|\le1/2$ for $0<\tau<\xi_2$. For $0<\xi<\xi_2$,
\[
  \int_0^{\xi}\ph(\tau)\,d\tau\le\int_0^{\xi}\Bigl(\log2+\tfrac12+2|\log\tau|\Bigr)d\tau
  =\xi\Bigl(\log2+\tfrac52+2|\log\xi|\Bigr)\le3\,\xi\,|\log\xi| ,
\]
while $\ph(\xi)\ge2|\log\xi|+\log2-1/2\ge|\log\xi|$. Hence $\Ip(\xi)\le3\xi\ph(\xi)$, and
\eqref{eq:phi1} follows from \eqref{eq:phi3}.
Finally \eqref{eq:slow} follows from \eqref{eq:profile-exp}.
\end{proof}

\begin{corollary}[Power nonlinearity]\label{cor:power}
Assume \eqref{eq:H1}--\eqref{eq:H4} and $\vartheta\equiv\vartheta_0$ on $\pOm$ for a constant
$\vartheta_0>0$. Let $q>3$ and let $f\in C^{0,\alpha}_{\mathrm{loc}}(\Om)$ with $f\ge0$ satisfy
\begin{equation}\label{eq:power-source}
  \limsup_{\dd(x)\to0}f(x)\,\dd(x)^{\alpha_0}<\infty\qquad\text{for some }\alpha_0<\frac{2q}{q-1} .
\end{equation}
Then \eqref{eq:main}--\eqref{eq:bc} with $\beta(t)=t^{q}$ has exactly one admissible large solution
$u$, and
\begin{equation}\label{eq:power-rate}
  \lim_{\dd(x)\to0}u(x)\,\dd(x)^{\frac{2}{q-1}}=\left(\frac{2(q+1)}{\vartheta_0\,(q-1)^{2}}\right)^{\frac{1}{q-1}} .
\end{equation}
\end{corollary}

\begin{proof}
By Lemma~\ref{lem:models} the standing assumptions and \eqref{eq:beta4} hold. By
\eqref{eq:profile-power}, $\beta(\ph(\sqrt{\vartheta_0}\,\dd))$ is a positive constant times
$\dd^{-2q/(q-1)}$, so \eqref{eq:power-source} gives
\[
  0\le \frac{f}{w\,\beta(\ph(\sqrt{\vartheta_0}\,\dd))}\le C\,f\,\dd^{\alpha_0}\,\dd^{\frac{2q}{q-1}-\alpha_0}\ \longrightarrow\ 0 ,
\]
and \eqref{eq:exact-hyp} holds with $\eta=0$. Theorem~\ref{thm:exact} gives existence, uniqueness
in $\Acl$ and \eqref{eq:exact-concl} with $\eta=0$. Since
\[
  \ph\bigl(\sqrt{\vartheta_0}\,\dd\bigr)=\left(\frac{2(q+1)}{\vartheta_0\,(q-1)^{2}}\right)^{\frac{1}{q-1}}\dd^{-\frac{2}{q-1}},
\]
we obtain \eqref{eq:power-rate}.
\end{proof}

The exponential nonlinearity requires no condition on the weights.

\begin{corollary}[Exponential nonlinearity]\label{cor:exp}
Assume \eqref{eq:H1}--\eqref{eq:H4}, and let $f\in C^{0,\alpha}_{\mathrm{loc}}(\Om)$ with $f\ge0$
satisfy
\begin{equation}\label{eq:exp-source}
  \limsup_{\dd(x)\to0}f(x)\,\dd(x)^{\alpha_0}<\infty\qquad\text{for some }\alpha_0<2 .
\end{equation}
Then \eqref{eq:main}--\eqref{eq:bc} with $\beta(t)=e^{t}-1$ has exactly one admissible large
solution $u$, and
\begin{equation}\label{eq:exp-rate}
  \lim_{\dd(x)\to0}\frac{u(x)}{|\log\dd(x)|}=2 .
\end{equation}
\end{corollary}

\begin{proof}
By Lemma~\ref{lem:models} the standing assumptions, \eqref{eq:beta4} and \eqref{eq:slow} hold. By
\eqref{eq:profile-exp},
\[
  \beta\bigl(\ph(\sqrt{\thmin}\,\dd)\bigr)=\frac{2}{\thmin\,\dd^{2}}\bigl(1+o(1)\bigr),
\]
so \eqref{eq:exp-source} gives
\[
  0\le \frac{f}{\beta(\ph(\sqrt{\thmin}\,\dd))}\le C\,f\,\dd^{\alpha_0}\,\dd^{2-\alpha_0}\ \longrightarrow\ 0 ,
\]
and \eqref{eq:slow-hyp} holds. Theorem~\ref{thm:slow} gives existence, uniqueness in $\Acl$ and
\eqref{eq:slow-concl}. Since $\ph(\dd)=2|\log\dd|+\log2+o(1)$ by \eqref{eq:profile-exp}, we obtain
\eqref{eq:exp-rate}.
\end{proof}

\begin{remark}\label{rem:variable}
For $\beta(t)=t^{q}$ with $q>3$ and a nonconstant $\vartheta$, Corollary~\ref{cor:RVrate} and
\eqref{eq:profile-power} give
\[
  \Bigl(\frac{2(q+1)}{\thmax(q-1)^{2}}\Bigr)^{\frac{1}{q-1}}
  \le\liminf_{\dd(x)\to0}u(x)\,\dd(x)^{\frac{2}{q-1}}
  \le\limsup_{\dd(x)\to0}u(x)\,\dd(x)^{\frac{2}{q-1}}
  \le\Bigl(\frac{2(q+1)}{\thmin(q-1)^{2}}\Bigr)^{\frac{1}{q-1}}
\]
for every $u\in\Acl$ when $f$ satisfies \eqref{eq:power-source}. One expects the sharp rate at a
boundary point $\bar x_0$ to be governed by $\vartheta(\bar x_0)$, as in the local case
\cite{GarciaMelian2007}. This would require barriers localized near $\bar x_0$, whose fractional
Laplacian must still be controlled along the whole boundary. We do not pursue this question here.
\end{remark}

\subsection*{Acknowledgments}
A.~Macancela-Bojorque was supported by ANID BECAS/DOCTORADO NACIONAL No.~21252790, and B.~Pichucho was supported by ANID BECAS/DOCTORADO NACIONAL No.~21220159.

\end{document}